\documentclass[11pt,a4paper]{article}
\usepackage[margin=27mm]{geometry}
\usepackage{amsmath,amssymb,amsthm,mathtools}
\usepackage{needspace}
\usepackage{xcolor}
\usepackage[hidelinks,unicode]{hyperref}
\hypersetup{pdfauthor={Fu Zhang, Zhou Yang, Qingxin Meng},
pdftitle={Degenerate Stochastic Linear--Quadratic Control and Backward Stochastic Riccati Equations with Compensating Measures}}
\newif\ifshowrevisions
\showrevisionsfalse
\definecolor{revisionred}{RGB}{184,0,0}
\newcommand{\revisioncolor}{\ifshowrevisions\color{revisionred}\fi}
\newcommand{\rev}[1]{{\revisioncolor #1}}
\newenvironment{revision}{\begingroup\revisioncolor}{\par\endgroup}
\newtheorem{theorem}{Theorem}[section]
\newtheorem{lemma}[theorem]{Lemma}
\newtheorem{prop}[theorem]{Proposition}
\newtheorem{cor}[theorem]{Corollary}
\theoremstyle{definition}
\newtheorem{definition}[theorem]{Definition}
\newtheorem{assumption}{Assumption}
\newtheorem*{remark}{Remark}
\numberwithin{equation}{section}
\newcommand{\R}{\mathbb R}
\newcommand{\Q}{\mathbb Q}
\newcommand{\E}{\mathbb E}
\newcommand{\Prob}{\mathbb P}
\newcommand{\F}{\mathcal F}
\newcommand{\FF}{\mathbb F}
\newcommand{\U}{\mathcal U}
\newcommand{\Sy}{\mathbb S}
\newcommand{\RR}{\mathcal R}
\newcommand{\essinf}{\operatorname*{ess\,inf}}
\newcommand{\tr}{\operatorname{tr}}
\newcommand{\Ran}{\operatorname{Ran}}
\newcommand{\ind}{\mathbf 1}
\newcommand{\T}{^{\top}}
\newcommand{\eps}{\varepsilon}
\newcommand{\cad}{c\`adl\`ag}
\newcommand{\Ito}{It\^o}
\newcommand{\ip}[2]{\langle #1,#2\rangle}
\newcommand{\doi}[1]{\href{https://doi.org/#1}{doi:\nolinkurl{#1}}}
\allowdisplaybreaks[2]
\title{\bfseries Degenerate Stochastic Linear--Quadratic Control and Backward Stochastic Riccati Equations with Compensating Measures}
\author{Fu Zhang\thanks{School of Mathematics, University of Shanghai for Science and Technology, Shanghai 200093, China. Email: \texttt{fuzhang82@gmail.com}. Fu Zhang's research is supported by the National Natural Science Foundation of China (No. 42450269).}
\quad Zhou Yang\thanks{School of Mathematics and Statistics, Guangdong University of Foreign Studies, Guangzhou 510006, China. Email: \texttt{10644438@qq.com}. Zhou Yang's research is supported by the National Natural Science Foundation of China (Nos. 12571512 and 12371470) and the Guangdong Basic and Applied Basic Research Foundation (No. 2026A1515011188).}
\quad Qingxin Meng\thanks{Corresponding author. Department of Mathematical Sciences, Huzhou Normal University, Huzhou, Zhejiang 313000, China. Email: \texttt{mqx@huznu.edu.cn}. Qingxin Meng's research is supported by the National Natural Science Foundation of China (Nos. 12671534 and 12271158).}}
\date{}
\begin{document}
\maketitle
\begin{abstract}
\begin{revision}
We study finite-horizon stochastic linear--quadratic control with bounded random coefficients and possibly indefinite cost weights.
Under a uniform quadratic lower bound on the conditional value at every stopping time, the value admits a bounded matrix representation even when no optimal control exists.
The value matrix satisfies a generalized backward stochastic Riccati equation with a positive semidefinite matrix-valued compensating measure.
A conditional cost identity uniquely identifies this value solution among bounded generalized solutions.
The measure vanishes on intervals where the effective control weight is uniformly positive; examples show that it may otherwise be absolutely continuous, singular continuous, or atomic.
We also analyze positive quadratic penalization of the control cost.
After integration against deterministic continuous time tests, the penalized Riccati nonlinearities converge weakly in \(L^2(\Omega)\) to the Schur-complement drift plus the compensating measure.
The costs of the penalized controls converge to the original value. The controls converge strongly to the minimum-norm optimizer when one exists, while their \(L^2\) norms diverge otherwise.
\end{revision}
\end{abstract}
\noindent\textbf{Keywords:} degenerate stochastic linear--quadratic control; backward stochastic Riccati equation; compensating measure; indefinite cost weights; dynamic programming; regularization.

\par\smallskip\noindent\rev{\textbf{MSC 2020:} 49N10, 93E20.}

\section{Introduction}
We consider stochastic linear--quadratic (LQ) control on a finite interval $[0,T]$. For an initial stopping time $\tau$ and a square-integrable initial state $\xi$, the state satisfies
\[
 dX_t=(A_tX_t+B_tu_t)dt+(C_tX_t+D_tu_t)dW_t,\qquad X_\tau=\xi,
\]
where $W$ is a Brownian motion, $X$ is the state, and $u$ is the control. The coefficient processes $A,B,C,D$ are bounded and may be random. Let $\U_{\tau,T}$ denote the predictable controls satisfying $\E\int_\tau^T|u_t|^2dt<\infty$. With bounded state, mixed, control, and terminal weights $Q,S,R,G$, respectively, the conditional cost and value are
\begin{align*}
 J(\tau,\xi;u)&=\E\left[\int_\tau^T(X_t\T Q_tX_t+2u_t\T S_tX_t+u_t\T R_tu_t)dt+X_T\T GX_T\;\middle|\;\F_\tau\right],\\
 V(\tau,\xi)&=\essinf_{u\in\U_{\tau,T}}J(\tau,\xi;u),
\end{align*}
where $\F_\tau$ is the information available at $\tau$. We seek a Riccati representation of $V$, including when its infimum is not attained by an admissible control.

Classical backward stochastic Riccati equation (BSRE) theory starts from positivity conditions on the cost weights \cite{r9,r3}. For example, when $S=0$, nonnegative state and terminal weights together with a uniformly positive definite control weight give the standard setting. Merely requiring the control weight to be positive semidefinite allows its uniform positive lower bound to fail, while indefinite weights permit negative cost directions. Under suitable additional conditions, equivalent-cost transformations reduce certain indefinite problems to problems with positive cost structure \cite{r12,r16}. A condition that directly accounts for the dynamics and all the weights is uniform convexity of the control functional \cite{r5}: for some deterministic $\delta>0$,
\[
 \E J(0,0;u)\ge\delta\E\int_0^T|u_t|^2dt,\qquad u\in\U_{0,T}.
\]
Under the bounded-coefficient assumptions of \cite{r5}, uniform convexity yields a unique optimal control and a strongly regular Riccati representation.

A natural relaxation is to require only nonnegativity of the zero-initial-state control cost:
\[
 J(0,0;u)\ge0\quad\Prob\text{-a.s.},\qquad u\in\U_{0,T}.
\]
For the quadratic control functional, this is a convexity condition. It is, however, too weak to ensure that the value is finite for nonzero initial states: the infimum can be $-\infty$, even though the cost of each admissible control is well defined and finite; see \cite[Example 5.2]{r6}. To obtain a finite-value representation without assuming uniform convexity, we impose a uniform quadratic lower bound on the conditional value:
\[
 V(\tau,\xi)=\essinf_{u\in\U_{\tau,T}}J(\tau,\xi;u)\ge-c_0|\xi|^2\quad\Prob\text{-a.s.},
\]
where one deterministic constant $c_0\ge0$ applies to every initial stopping time $\tau$ and square-integrable initial state $\xi$. \rev{This implies convexity by taking $\xi=0$.}

The value representation must also account for what can happen when the effective control weight becomes singular. Write $K$ for the matrix coefficient of the quadratic value and $L$ for its Brownian integrand, and abbreviate
\begin{align*}
 N_t&=R_t+D_t\T K_tD_t,\\
 M_t&=B_t\T K_t+D_t\T(K_tC_t+L_t)+S_t,\\
 \RR_t&=A_t\T K_t+K_tA_t+C_t\T K_tC_t+C_t\T L_t+L_tC_t+Q_t.
\end{align*}
In the uniformly convex setting of \cite{r5}, the Riccati representation has the form
\[
 dK_t=[-\RR_t+M_t\T N_t^{-1}M_t]dt+L_t\,dW_t,\qquad K_T=G,
\]
and $N$ is uniformly positive definite, the strong regularity property of the solution. We allow this uniform positive lower bound to fail, including singular $N$. In this degenerate regime, the value equation takes the form
\[
 dK_t=[-\RR_t+M_t\T N_t^\dagger M_t]dt+d\Lambda_t+L_t\,dW_t,\qquad K_T=G,
\]
with $N_t\ge0$ and $\Ran M_t\subseteq\Ran N_t$ almost everywhere. Here $N^\dagger$ is the Moore--Penrose inverse, $\Ran$ denotes the column space, and $\Lambda(dt)$ is a positive semidefinite matrix-valued measure. The additional measure represents a finite-variation contribution that can persist after quadratic minimization.

For example, for $dX_s=u_sds$, $X_t=x$, and cost
\[
 \int_t^T X_s^2ds+gX_T^2,\qquad g\ge0,
\]
reducing the state linearly to zero in time $h\in(0,T-t)$ gives cost $x^2h/3$ and control energy $x^2/h$. Hence $K_t=0$ for $t<T$ and $K_T=g$; the value before $T$ is not attained when $x\ne0$. Although the pseudoinverse term is zero, the value coefficient satisfies
\[
 dK_t=-dt+d\Lambda_t,\qquad \Lambda(dt)=dt+g\delta_T(dt),
\]
where $\delta_T$ is the unit mass at $T$. The density balances the running cost, and, when $g>0$, the terminal atom accounts for the jump of $K$.

Under standard positivity conditions on the cost, classical Riccati theory represents the value and produces an optimal control. For random coefficients, Tang \cite{r9} established BSRE existence and uniqueness through stochastic Hamiltonian systems. Under uniformly positive control weight, Tang \cite{r3} derived a continuous Riccati semimartingale from the value by dynamic programming, Doob--Meyer decomposition, and an inverse flow. Zhang, Dong, and Meng \cite{r13} extended this value-flow construction to jump-diffusion control.

Indefinite LQ theory relaxes the sign restrictions on the cost weights while seeking conditions that still ensure optimal controls and Riccati solvability. Chen, Li, and Zhou \cite{r1} showed that negative control weights can be compatible with well-posedness when controls enter the diffusion. For random coefficients, Hu and Zhou \cite{r10} and Qian and Zhou \cite{r11} established solvability for specific indefinite classes. Further sufficient conditions use equivalent-cost transformations \cite{r12,r16}, subsolutions with a strict control margin \cite[Theorem 3.2]{r4}, and completion of squares under an additional positivity condition \cite{r17}. \rev{Kohlmann and Tang \cite{r23} obtain existence in a singular LQ setting using coercivity of the terminal risk and uniform positivity of the control-diffusion Gram matrix.} Sun, Xiong, and Yong \cite[Theorem 6.1 and Lemma 6.6]{r5} formulated a condition on the whole control functional: uniform convexity yields a strongly regular Riccati solution and optimal feedback. Their theorem supplies the penalized solutions used below.

\begin{revision}
With deterministic coefficients, Ait Rami, Moore, and Zhou \cite{r2} use a pseudoinverse and a range condition in the generalized differential Riccati equation. Ferrante and Ntogramatzidis \cite{r8} study the corresponding algebraic equation for impulse-free deterministic LQ control. Sun, Li, and Yong \cite{r6} distinguish open-loop and closed-loop solvability and characterize finiteness by regularization. Their Section~7 already exhibits a terminal discontinuity of the value matrix. With random coefficients and $S=0$, L\"u, Wang, and Zhang \cite[Theorem 2.1]{r21} characterize the existence of optimal feedback operators through a BSRE allowing singular $N$, with $\Ran M\subseteq\Ran N$ and $N^\dagger M\in L^\infty(\Omega;L^2(0,T))$. Wang \cite{r22} derives necessary pseudoinverse BSRE conditions from closed-loop optimality. These random-coefficient results concern feedback realization or conditions derived from closed-loop optimality. We identify the value equation when an open-loop minimizer may not exist: a positive finite-variation measure remains after the Schur-complement drift is extracted.

For jump-diffusions under uniform convexity, Ma and Meng \cite[version 2, Lemma 4.1]{r14} eliminate the nonnegative remainder in their value-process construction, and Ding, Wen, Xiong, and Zhang \cite[version 3]{r7} obtain a maximal strongly regular solution and a closed-loop representation. Ma, Liu, and Meng \cite{r15} treat recursive costs under transformed uniform convexity.

Our first main result establishes a Riccati representation of the value under bounded random coefficients and a uniform quadratic lower bound at every initial stopping time. There is a unique bounded generalized solution $(K,L,\Lambda)$ satisfying the dynamic programming compatibility condition, and $V(\tau,\xi)=\xi\T K_\tau\xi$ for every stopping time $\tau$ and every square-integrable $\F_\tau$-measurable initial state $\xi$ (Theorem~\ref{th:main}). The conditional cost identity characterizes compatibility by a vanishing conditional essential infimum of the nonnegative residual. This representation allows singular $N$ and unattained infima. Uniform positivity of $N$ on a stochastic interval eliminates compensation, including at its right endpoint (Theorem~\ref{th:local}).

Our second main result identifies the compensating measure through regularization. The nonlinear drift measures of the regularized Riccati equations converge to $M\T N^\dagger M\,dt+\Lambda(dt)$, weakly in $L^2(\Omega)$ after integration against each deterministic continuous matrix-valued function of time (Theorem~\ref{th:reg}). Thus their limit on the original probability space is the Schur-complement drift plus the compensating measure. The regularized optimal controls are nearly optimal for the original problem; they converge strongly to the minimum-norm optimizer when the value is attained, and their $L^2$ norms diverge otherwise (Proposition~\ref{prop:penatt}). The examples exhibit absolutely continuous, singular continuous, and atomic compensation, including concentration at the terminal time.

\end{revision}
Section 2 states the assumptions and main theorem. Section 3 constructs the value semimartingale, and Section 4 proves verification, uniqueness, and local elimination of the measure. Section 5 treats regularization and attainment, followed by the examples in Section 6.
\section{Problem formulation and main result}
\subsection{Model and assumptions}
Work on a complete probability space $(\Omega,\F,\Prob)$ equipped with the usual augmentation $\FF=(\F_t)_{0\le t\le T}$ of the natural filtration of a one-dimensional Brownian motion $W$. Write $\E_\tau=\E[\,\cdot\mid\F_\tau]$ for conditional expectation at a stopping time $\tau$. A finite-dimensional Brownian extension requires componentwise versions of the diffusion covariations, Riccati coefficients, and inverse-flow formula. The positive integers $n,m$ are the state and control dimensions; $I_n$ denotes the identity matrix. Generic deterministic constants are denoted by $c$ and may change between estimates.

The space $\Sy^n$ consists of symmetric $n\times n$ matrices; $\Sy^n_+$ is its positive semidefinite cone. Matrix order is the Loewner order. We use the Frobenius norm $|\cdot|$ and inner product $\ip UV=\tr(U\T V)$. For stopping times $\tau\le\sigma$, put
\[
 \U_{\tau,\sigma}=L^2_{\FF}(\tau,\sigma;\R^m),\qquad \|u\|_2^2=\E\int_\tau^\sigma|u_t|^2dt.
\]
Processes in this space are predictable, up to $dt\otimes d\Prob$ equivalence. For $\xi\in L^2(\F_\tau;\R^n)$ and $u\in\U_{\tau,T}$, let $X=X^{\tau,\xi,u}$ solve
\begin{equation}\label{eq:state}
 dX_t=(A_tX_t+B_tu_t)dt+(C_tX_t+D_tu_t)dW_t,\qquad X_\tau=\xi .
\end{equation}
Define
\begin{align}
 \ell_t(x,u)&=x\T Q_tx+2u\T S_tx+u\T R_tu,\label{eq:ell}\\
 J(\tau,\xi;u)&=\E_\tau\left[\int_\tau^T\ell_t(X_t,u_t)dt+X_T\T GX_T\right],\qquad
 V(\tau,\xi)=\essinf_{u\in\U_{\tau,T}}J(\tau,\xi;u).\label{eq:cost}
\end{align}
\begin{assumption}\label{ass:coeff}
The coefficient processes are predictable and satisfy
\begin{gather*}
 A,C\in L^\infty(\Omega\times[0,T];\R^{n\times n}),\qquad B,D\in L^\infty(\Omega\times[0,T];\R^{n\times m}),\\
 Q\in L^\infty(\Omega\times[0,T];\Sy^n),\qquad S\in L^\infty(\Omega\times[0,T];\R^{m\times n}),\\
 R\in L^\infty(\Omega\times[0,T];\Sy^m),\qquad G\in L^\infty(\F_T;\Sy^n).
\end{gather*}
\end{assumption}
\begin{assumption}\label{ass:lower}
There is a deterministic constant $c_0\in[0,\infty)$ such that, for every stopping time $\tau$ and every $\xi\in L^2(\F_\tau;\R^n)$,
\begin{equation}\label{eq:low}
 V(\tau,\xi)\ge-c_0|\xi|^2\quad\Prob\text{-a.s.}
\end{equation}
\end{assumption}
One sufficient coefficient condition for Assumption~\ref{ass:lower} is
\[
 G\ge0,\qquad
 \begin{pmatrix}Q_t&S_t\T\\ S_t&R_t\end{pmatrix}\ge0
 \quad dt\otimes d\Prob\text{-a.e.};
\]
then $J(\tau,\xi;u)\ge0$ for every admissible control and \eqref{eq:low} holds with $c_0=0$. Section~6 also verifies \eqref{eq:low} directly in examples with unattained values.
Under Assumption 1, the conditional state estimate gives
\[
 \E_\tau\sup_{\tau\le t\le T}|X_t|^2\le c_1\left(|\xi|^2+\E_\tau\int_\tau^T|u_t|^2dt\right).
\]
Taking zero control and using the boundedness of the cost coefficients, we obtain, after increasing $c_1$ if necessary,
\begin{equation}\label{eq:bounds}
 -c_0|\xi|^2\le V(\tau,\xi)\le J(\tau,\xi;0)\le c_1|\xi|^2 .
\end{equation}
Here $c_1$ depends only on $T$ and the coefficient bounds, and all inequalities hold almost surely.

\subsection{Generalized Riccati equation and main result}
For $P,Z\in\Sy^n$ define the following predictable coefficient maps:
\begin{align}
 N_t(P)&=R_t+D_t\T P D_t,\label{eq:N}\\
 M_t(P,Z)&=B_t\T P+D_t\T(PC_t+Z)+S_t,\label{eq:M}\\
 \RR_t(P,Z)&=A_t\T P+PA_t+C_t\T PC_t+C_t\T Z+ZC_t+Q_t.\label{eq:R}
\end{align}
When $N_t(P)\ge0$ and $\Ran M_t(P,Z)\subseteq\Ran N_t(P)$, set
\begin{equation}\label{eq:H}
 H_t(P,Z)=M_t(P,Z)\T N_t(P)^\dagger M_t(P,Z),\qquad F_t(P,Z)=N_t(P)^\dagger M_t(P,Z).
\end{equation}

\begin{definition}\label{def:gen}
A bounded generalized Riccati solution is a triple $(K,L,\Lambda)$ with the following properties:
\begin{enumerate}
\item[(i)] $K$ is an adapted \cad{} $\Sy^n$-valued process. There is a deterministic constant $c_K<\infty$ such that $\sup_{0\le t\le T}|K_t|\le c_K$ almost surely.
\item[(ii)] $L$ is a predictable $\Sy^n$-valued process satisfying $\int_0^T|L_t|^2dt<\infty$ almost surely.
\item[(iii)] $\Lambda$ is an $\Sy^n$-valued random measure on $(0,T]$. Outside a single $\Prob$-null set, $\Lambda(E)\in\Sy^n_+$ for every Borel set $E\subseteq(0,T]$. Its cumulative process $\Lambda_t=\Lambda((0,t])$ is predictable and \cad{}, with $\Lambda_0=0$.
\end{enumerate}
The triple satisfies the generalized backward stochastic Riccati system
\begin{equation}\label{eq:bsre}
\begin{cases}
 dK_t=-\RR_t(K_t,L_t)dt+H_t(K_t,L_t)dt+d\Lambda_t+L_t\,dW_t,\\
 K_T=G\quad\Prob\text{-a.s.},\\
 N_t(K_t)\ge0,\qquad \Ran M_t(K_t,L_t)\subseteq\Ran N_t(K_t).
\end{cases}
\end{equation}
The first line of \eqref{eq:bsre} is an equality of semimartingales on $[0,T]$. The positivity and range conditions hold $dt\otimes d\Prob$-almost everywhere.
\end{definition}
For any $\Sy^n$-valued processes $K,L$, abbreviate $N_t=N_t(K_t)$, $M_t=M_t(K_t,L_t)$, and $\RR_t=\RR_t(K_t,L_t)$. When $N_t\ge0$ and $\Ran M_t\subseteq\Ran N_t$, also write $H_t=H_t(K_t,L_t)$ and $F_t=F_t(K_t,L_t)$.

\begin{remark}[Properties of bounded generalized solutions]
Under Assumption~\ref{ass:coeff}, every bounded generalized solution satisfies
\begin{equation}\label{eq:pathfinite}
 \int_0^T\tr H_tdt<\infty,\qquad \tr\Lambda_T<\infty
 \quad\Prob\text{-a.s.}
\end{equation}
Indeed, $|\RR_t|\le c(1+|L_t|)$ and Cauchy--Schwarz give $\int_0^T|\RR_t|dt<\infty$, while $\int_0^\cdot L_s\,dW_s$ is continuous on $[0,T]$. Taking traces in \eqref{eq:bsre}, for $t<T$,
\begin{align*}
 0\le\int_0^t\tr H_sds+\tr\Lambda_t
 &=\tr(K_t-K_0)+\int_0^t\tr\RR_sds-\int_0^t\tr L_s\,dW_s\\
 &\le2\sqrt n\,c_K+\sqrt n\int_0^T|\RR_s|ds
       +\sup_{0\le r\le T}\left|\int_0^r\tr L_s\,dW_s\right|<\infty .
\end{align*}
Both terms on the left are nonnegative and increasing. Monotone convergence as $t\uparrow T$ gives $\int_0^T\tr H_sds<\infty$. Also, $\tr\Lambda_T<\infty$ since the cumulative process $\Lambda$ is matrix-valued and \cad{} on $[0,T]$.
Positivity then makes $\Lambda$ a finite matrix measure.
\end{remark}

The time integrals and the Brownian integral in \eqref{eq:bsre} are continuous. Taking jumps gives, outside a single $\Prob$-null set,
\[
 \Delta K_t:=K_t-K_{t-}=\Lambda(\{t\})\ge0,\qquad 0<t\le T .
\]
Thus $K$ has positive semidefinite jump increments and is continuous precisely when $\Lambda$ is atomless.
Since $K-\Lambda$ is continuous and adapted and $\Lambda$ is predictable, $K$ is predictable. The coefficient maps are evaluated at $K_t$, with predictable extensions on exceptional sets; replacing $K_t$ by $K_{t-}$ does not change their $dt$ integrals.

For a bounded generalized solution $(K,L,\Lambda)$, define its residual on $(\tau,\sigma]$ by
\begin{equation}\label{eq:res}
 \mathcal D_{\tau,\sigma}(\xi,u)=\E_\tau\left[\int_{(\tau,\sigma]}X_t\T\Lambda(dt)X_t+
 \int_\tau^\sigma(u_t+F_tX_t)\T N_t(u_t+F_tX_t)dt\right].
\end{equation}
The measure integral is over $(\tau,\sigma]$, matching the increment $K_\sigma-K_\tau$: an atom at $\tau$ is already included in $K_\tau$, whereas an atom at $\sigma$ contributes to $K_\sigma$. At every such atom, continuity of $X$ gives $X_t=X_{t-}$. Since $\Lambda$ and $N_t$ are positive semidefinite, both integrals in \eqref{eq:res} are nonnegative and define $\mathcal D_{\tau,\sigma}$ as an extended conditional expectation. Proposition~\ref{prop:ver} shows that these integrals are integrable.
\begin{definition}\label{def:compat}
A bounded generalized Riccati solution $(K,L,\Lambda)$ of \eqref{eq:bsre} satisfies the dynamic programming compatibility condition if, for all stopping times $\tau\le\sigma$ and all $\xi\in L^2(\F_\tau;\R^n)$,
\begin{equation}\label{eq:compat}
 \essinf_{u\in\U_{\tau,\sigma}}\mathcal D_{\tau,\sigma}(\xi,u)=0 .
\end{equation}
\end{definition}
\begin{theorem}\label{th:main}
Under Assumptions 1--2, there exists a unique bounded generalized Riccati solution $(K,L,\Lambda)$ of \eqref{eq:bsre} satisfying the dynamic programming compatibility condition \eqref{eq:compat}. It represents the value through
\begin{equation}\label{eq:value}
 V(\tau,\xi)=\xi\T K_\tau\xi
\end{equation}
for all stopping times $\tau$ and $\xi\in L^2(\F_\tau;\R^n)$. Moreover,
\begin{equation}\label{eq:BMO}
 \sup_\tau\left\|\E_\tau\left[\int_\tau^T(|L_t|^2+\tr H_t)dt+\tr\Lambda((\tau,T])\right]\right\|_\infty<\infty .
\end{equation}
Uniqueness means indistinguishability of $K$, equality of $L$ $dt\otimes d\Prob$-almost everywhere, and pathwise equality of the random measures $\Lambda$ \rev{outside a single null set}.
\end{theorem}
In particular, $\int L\,dW$ is a BMO martingale, where the BMO norm is the square root of the supremum in \eqref{eq:BMO} restricted to $|L|^2$. The proof of Theorem~\ref{th:main} is completed in Section 4, using the construction in Section 3.
\section{Construction of the value semimartingale}
\subsection{Quadraticity and dynamic programming}
We first establish the quadratic representation of the value and its dynamic programming principle \eqref{eq:dpp}.
\begin{lemma}\label{lem:dpp}
Under Assumptions 1--2, for every stopping time $\tau$ there is a unique bounded $\F_\tau$-measurable symmetric matrix $K(\tau)$ such that, for every $\xi\in L^2(\F_\tau;\R^n)$,
\begin{equation}\label{eq:family}
 V(\tau,\xi)=\xi\T K(\tau)\xi,\qquad -c_0I_n\le K(\tau)\le c_1I_n.
\end{equation}
For every bounded $\F_\tau$-measurable scalar $\eta$,
\[
 V(\tau,\eta\xi)=\eta^2V(\tau,\xi).
\]
For stopping times $\tau\le\sigma$,
\begin{equation}\label{eq:dpp}
 V(\tau,\xi)=\essinf_{u\in\U_{\tau,\sigma}}\E_\tau\left[\int_\tau^\sigma\ell_t(X_t,u_t)dt+V(\sigma,X_\sigma)\right].
\end{equation}
\end{lemma}
\begin{proof}
Fix a stopping time $\tau$. We first construct decreasing approximations to the conditional value, then prove the quadratic representation and dynamic programming.

\emph{Step 1: Approximation of the conditional value.} Fix $\xi\in L^2(\F_\tau;\R^n)$. For $u,v\in\U_{\tau,T}$, set $A=\{J(\tau,\xi;u)\le J(\tau,\xi;v)\}\in\F_\tau$. The pasted control $w=\ind_Au+\ind_{A^c}v$ is admissible and gives
\[
 J(\tau,\xi;w)=J(\tau,\xi;u)\wedge J(\tau,\xi;v).
\]
The countable approximation theorem for essential infima \rev{\cite[Proposition E.1 and Corollary E.2, with reversed signs]{r20}} gives $v^k\in\U_{\tau,T}$ with $V(\tau,\xi)=\inf_k J(\tau,\xi;v^k)$. Successive pasting with the zero control then gives $u^j\in\U_{\tau,T}$ such that
\[
 J(\tau,\xi;u^j)=J(\tau,\xi;0)\wedge\min_{1\le k\le j}J(\tau,\xi;v^k)\downarrow V(\tau,\xi),
\]
By \eqref{eq:low} and \eqref{eq:bounds},
\[
 0\le J(\tau,\xi;u^j)-V(\tau,\xi)\le J(\tau,\xi;0)+c_0|\xi|^2\le c|\xi|^2.
\]
Dominated convergence and $V(\tau,\xi)\le J(\tau,\xi;u)$ for every $u$ yield
\[
 \E V(\tau,\xi)=\lim_j\E J(\tau,\xi;u^j)
 =\inf_{u\in\U_{\tau,T}}\E J(\tau,\xi;u).
\]

\emph{Step 2: Quadratic identities and locality of the value.} For $\xi,\eta\in L^2(\F_\tau;\R^n)$, linearity of the state equation and the quadratic cost give
\[
 J(\tau,\xi+\eta;u+v)+J(\tau,\xi-\eta;u-v)=2J(\tau,\xi;u)+2J(\tau,\eta;v).
\]
Choose the decreasing minimizing sequences $u^j,v^j$ from Step 1 for $\xi,\eta$, respectively. Then
\begin{align*}
 V(\tau,\xi+\eta)+V(\tau,\xi-\eta)
 &\le J(\tau,\xi+\eta;u^j+v^j)+J(\tau,\xi-\eta;u^j-v^j)\\
 &=2J(\tau,\xi;u^j)+2J(\tau,\eta;v^j)\longrightarrow 2V(\tau,\xi)+2V(\tau,\eta).
\end{align*}
Conversely, for controls $a,b$ starting from $\xi+\eta,\xi-\eta$, respectively, the controls $(a+b)/2,(a-b)/2$ start from $\xi,\eta$ and give
\[
 2V(\tau,\xi)+2V(\tau,\eta)\le J(\tau,\xi+\eta;a)+J(\tau,\xi-\eta;b).
\]
Minimizing separately in $a$ and $b$ proves
\begin{equation}\label{eq:para}
 V(\tau,\xi+\eta)+V(\tau,\xi-\eta)=2V(\tau,\xi)+2V(\tau,\eta).
\end{equation}
For a deterministic $a\ne0$, control scaling is bijective and $J(\tau,a\xi;au)=a^2J(\tau,\xi;u)$; also $V(\tau,0)=0$ by \eqref{eq:low} and zero control. Thus $V(\tau,a\xi)=a^2V(\tau,\xi)$ for every $a\in\R$. For $A\in\F_\tau$, the conditional costs agree on $A$ when the initial states do:
\[
 \ind_A J(\tau,\xi;u)=\ind_A J(\tau,\ind_A\xi;u).
\]
Taking essential infima and using $V(\tau,0)=0$ on $A^c$ gives $V(\tau,\ind_A\xi)=\ind_A V(\tau,\xi)$.

\emph{Step 3: Construction of the matrix and extension to random initial states.} Let $\mathfrak q(\xi)=\E V(\tau,\xi)$ and $\mathfrak q_+(\xi)=\mathfrak q(\xi)+c_0\|\xi\|_{L^2(\Omega)}^2$. Step 2 and \eqref{eq:bounds} show that $\mathfrak q_+$ is a nonnegative quadratic form with
\[
 0\le \mathfrak q_+(\xi)\le(c_0+c_1)\|\xi\|_{L^2(\Omega)}^2 .
\]
The Cauchy--Schwarz inequality for the nonnegative quadratic form $\mathfrak q_+$ gives
\begin{align*}
 |\mathfrak q(\xi)-\mathfrak q(\eta)|&\le \mathfrak q_+(\xi-\eta)^{1/2}\mathfrak q_+(\xi+\eta)^{1/2}
 +c_0\big|\,\|\xi\|_{L^2(\Omega)}^2-\|\eta\|_{L^2(\Omega)}^2\big|\\
 &\le (2c_0+c_1)\|\xi-\eta\|_{L^2(\Omega)}
 (\|\xi\|_{L^2(\Omega)}+\|\eta\|_{L^2(\Omega)}).
\end{align*}
Define $K_{ij}(\tau)=\tfrac14\{V(\tau,e_i+e_j)-V(\tau,e_i-e_j)\}$, where $e_i$ are the standard basis vectors. By Step 2, on a common event of probability one,
\[
 V(\tau,x)=x\T K(\tau)x,\qquad -c_0|x|^2\le x\T K(\tau)x\le c_1|x|^2,\quad x\in\Q^n .
\]
Density of $\Q^n$ gives $-c_0I_n\le K(\tau)\le c_1I_n$. For a simple random vector $\zeta=\sum_{k=1}^r\ind_{A_k}x_k$, where $(A_k)_{k=1}^r$ is an $\F_\tau$-measurable partition and $x_k\in\Q^n$, locality gives
\[
 \ind_{A_k}V(\tau,\zeta)=V(\tau,\ind_{A_k}\zeta)=\ind_{A_k}V(\tau,x_k),\qquad V(\tau,\zeta)=\zeta\T K(\tau)\zeta .
\]
For general $\xi\in L^2(\F_\tau;\R^n)$, choose such simple $\xi_j\to\xi$ in $L^2$. Continuity of $\mathfrak q$ and boundedness of $K(\tau)$ imply, for every $A\in\F_\tau$,
\[
 \E[\ind_A V(\tau,\xi)]=\lim_j\mathfrak q(\ind_A\xi_j)=\lim_j\E[\ind_A\xi_j\T K(\tau)\xi_j]=\E[\ind_A\xi\T K(\tau)\xi].
\]
This proves \eqref{eq:family} for every square-integrable initial state. It also gives $V(\tau,\eta\xi)=\eta^2V(\tau,\xi)$ for bounded $\eta\in L^\infty(\F_\tau)$; polarization gives uniqueness.

\emph{Step 4: Dynamic programming.} Fix $\tau\le\sigma$ and denote the right-hand side of \eqref{eq:dpp} by $V_{\tau,\sigma}(\xi)$. For a fixed prefix control $u\in\U_{\tau,\sigma}$, apply Step 1 at $(\sigma,X_\sigma)$ to obtain continuation controls $v^j$. The concatenation $u\oplus v^j$ satisfies
\[
 J(\tau,\xi;u\oplus v^j)=\E_\tau\left[\int_\tau^\sigma\ell_t(X_t,u_t)dt+J(\sigma,X_\sigma;v^j)\right].
\]
Since $0\le J(\sigma,X_\sigma;v^j)-V(\sigma,X_\sigma)\le c|X_\sigma|^2\in L^1$, conditional dominated convergence yields
\[
 J(\tau,\xi;u\oplus v^j)\downarrow \E_\tau\left[\int_\tau^\sigma\ell_t(X_t,u_t)dt+V(\sigma,X_\sigma)\right].
\]
Each term on the left is at least $V(\tau,\xi)$. Taking the essential infimum over prefix controls gives $V(\tau,\xi)\le V_{\tau,\sigma}(\xi)$. Conversely, split any full control $w$ into its prefix and continuation. The tower property gives
\begin{align*}
 J(\tau,\xi;w)&=\E_\tau\left[\int_\tau^\sigma\ell_t(X_t,w_t)dt+J(\sigma,X_\sigma;w|_{(\sigma,T]})\right]\\
 &\ge\E_\tau\left[\int_\tau^\sigma\ell_t(X_t,w_t)dt+V(\sigma,X_\sigma)\right]\ge V_{\tau,\sigma}(\xi).
\end{align*}
Taking the essential infimum over $w$ gives $V(\tau,\xi)\ge V_{\tau,\sigma}(\xi)$, which proves \eqref{eq:dpp}.
\end{proof}

\subsection{Right-continuity and aggregation}
Lemma~\ref{lem:dpp} provides a value matrix $K(\tau)$ at each stopping time $\tau$. In this subsection, we assemble these matrices into an adapted \cad{} semimartingale $K$ satisfying $K_\tau=K(\tau)$ almost surely for every stopping time $\tau$ taking values in $[0,T]$; this is an aggregation of the family.

Fix an initial stopping time $\tau$, an initial state $\xi\in L^2(\F_\tau;\R^n)$, and a control $u\in\U_{\tau,T}$, and let $X=X^{\tau,\xi,u}$ be the corresponding state. For each stopping time $\theta$ with $\tau\le\theta\le T$, define
\begin{equation}\label{eq:Y}
 Y^u_\theta=\int_\tau^\theta\ell_t(X_t,u_t)dt+V(\theta,X_\theta),\qquad \tau\le\theta\le T.
\end{equation}
Here $\tau,\xi$, and $u$ are fixed, while $\theta$ indexes the family. For any stopping times $\rho,\theta$ with $\tau\le\rho\le\theta\le T$, dynamic programming \eqref{eq:dpp} gives
\[
 V(\rho,X_\rho)\le \E_\rho\left[\int_\rho^\theta\ell_t(X_t,u_t)dt+V(\theta,X_\theta)\right],\qquad Y^u_\rho\le\E_\rho Y^u_\theta .
\]
Thus $\{Y^u_\theta:\theta\text{ is a stopping time},~\tau\le\theta\le T\}$ is a submartingale system. The bound
\[
 |Y^u_\theta|\le c\left(\sup_{\tau\le t\le T}|X_t|^2+\int_\tau^T|u_t|^2dt\right)
\]
shows that it is of class D.
\begin{lemma}\label{lem:agg}
Under Assumptions 1--2, the family of symmetric-matrix-valued random variables $K(\tau)$ from Lemma~\ref{lem:dpp}, indexed by stopping times $\tau$ taking values in $[0,T]$, admits a bounded adapted \cad{} semimartingale aggregation $K$. There are a predictable symmetric finite-variation process $\mu$, with $\mu_0=0$, and a predictable $L$ \rev{with $\int_0^T|L_t|^2dt<\infty$ almost surely} such that
\begin{equation}\label{eq:semi}
 dK_t=d\mu_t+L_t\,dW_t,\qquad K_T=G.
\end{equation}
\end{lemma}
\begin{proof}
We follow the value-system approach in \cite[Corollary 4.2 and the proof of Theorem 4.3]{r3}.

\emph{Step 1. Right-continuity in expectation.} Fix stopping times $\tau_j\downarrow\tau$ and $\xi\in L^2(\F_\tau;\R^n)$. The bounds in \eqref{eq:family} give, uniformly in $\theta$,
\[
 \E|V(\theta,\eta)-V(\theta,\zeta)|\le c\|\eta-\zeta\|_{L^2(\Omega)}
 (\|\eta\|_{L^2(\Omega)}+\|\zeta\|_{L^2(\Omega)}),\qquad \eta,\zeta\in L^2(\F_\theta;\R^n).
\]
For a fixed $v\in\U_{\tau,T}$, let $X^v$ start from $(\tau,\xi)$. Applying the state estimate to $X^v-\xi$ yields
\begin{equation}\label{eq:cont}
 \E|X^v_{\tau_j}-\xi|^2\le c\E\int_\tau^{\tau_j}(|\xi|^2+|v_t|^2)dt\longrightarrow0\qquad(j\to\infty).
\end{equation}
Consequently,
\[
 \E|V(\tau_j,X^v_{\tau_j})-V(\tau_j,\xi)|\longrightarrow0,\qquad
 \E\int_\tau^{\tau_j}|\ell_t(X^v_t,v_t)|dt\longrightarrow0 .
\]
Using zero control in \eqref{eq:dpp} gives
\[
 \E V(\tau,\xi)\le \E\left[\int_\tau^{\tau_j}\ell_t(X^0_t,0)dt+V(\tau_j,X^0_{\tau_j})\right]
 =\E V(\tau_j,\xi)+o(1).
\]
For $a>0$, Step 1 of Lemma~\ref{lem:dpp} provides $u\in\U_{\tau,T}$ with $\E J(\tau,\xi;u)\le\E V(\tau,\xi)+a$. Its restriction after $\tau_j$ is admissible; the same limits and the definition of $V(\tau_j,\cdot)$ give
\[
 \E V(\tau_j,\xi)\le
 \E\left[\int_\tau^{\tau_j}\ell_t(X^u_t,u_t)dt+V(\tau_j,X^u_{\tau_j})\right]+o(1)
 \le\E V(\tau,\xi)+a+o(1).
\]
Letting $j\to\infty$ and then $a\downarrow0$ proves $\E V(\tau_j,\xi)\to\E V(\tau,\xi)$.

\emph{Step 2. Aggregation of the scalar submartingale systems.} Fix $x\in\R^n$ and $u\in\U_{0,T}$, and let $X$ start from $(0,x)$. The family $Y^u$ in \eqref{eq:Y}, with initial time zero, is a class-D submartingale system. For stopping times $\theta_j\downarrow\theta$, write
\begin{align*}
 \E Y^u_{\theta_j}-\E Y^u_\theta&=\E\int_\theta^{\theta_j}\ell_t(X_t,u_t)dt+\E[V(\theta_j,X_{\theta_j})-V(\theta_j,X_\theta)]\\
 &\quad+\E[V(\theta_j,X_\theta)-V(\theta,X_\theta)]\longrightarrow0 .
\end{align*}
Here the first term vanishes by integrability, the second by $X_{\theta_j}\to X_\theta$ in $L^2$ and the quadratic estimate in Step 1, and the third by Step 1 with initial state $X_\theta$.
The submartingale regularization theorem \cite[Section 1.3]{r19} now gives a \cad{} submartingale $\widetilde Y^u$ agreeing with $Y^u$ at deterministic times. To verify equality at an arbitrary stopping time $\theta$, choose finite-valued dyadic stopping times $\theta_j\downarrow\theta$.

\begin{revision}
For each value $t_i$ of $\theta_j$, set $A_i=\{\theta_j=t_i\}\in\F_{t_i}\cap\F_{\theta_j}$. On $A_i$, $X_{\theta_j}=X_{t_i}$. Given a control after $t_i$, use it on $A_i\cap\{\theta_j<s\le T\}$ and use zero elsewhere. This gives a predictable admissible control after $\theta_j$. The reverse construction starts with a control after $\theta_j$ and restricts it to $A_i\cap\{t_i<s\le T\}$. State uniqueness gives the same paths and costs on $A_i$ in both constructions. The conditional costs agree there because, for $B\in\F_{\theta_j}$, $B\cap A_i\in\F_{t_i}$, and conversely for $B\in\F_{t_i}$. Applying Step~1 of Lemma~\ref{lem:dpp} to decreasing cost sequences in the two directions gives
\[
 \ind_{A_i}V(\theta_j,X_{\theta_j})=\ind_{A_i}V(t_i,X_{t_i})\quad\Prob\text{-a.s.}
\]
The accumulated running costs also agree on $A_i$. Summing over $i$ yields $Y^u_{\theta_j}=\widetilde Y^u_{\theta_j}$ almost surely.
\end{revision}
Right-continuity and the class-D bound imply
\[
 Y^u_{\theta_j}=\widetilde Y^u_{\theta_j}\longrightarrow\widetilde Y^u_\theta\ \text{in }L^1,\qquad
 \E_\theta Y^u_{\theta_j}\longrightarrow\widetilde Y^u_\theta\ \text{in }L^1 .
\]
Passing to the limit in $Y^u_\theta\le \E_\theta Y^u_{\theta_j}$ gives
\[
 Y^u_\theta\le\widetilde Y^u_\theta\quad\Prob\text{-a.s.},\qquad
 \E Y^u_\theta=\lim_j\E Y^u_{\theta_j}=\E\widetilde Y^u_\theta .
\]
Thus $Y^u_\theta=\widetilde Y^u_\theta$ almost surely for every stopping time $\theta$.

\emph{Step 3. Construction and semimartingale decomposition of $K$.} Let $\Phi$ be the zero-control fundamental matrix and $\Psi$ its inverse:
\[
 d\Phi_t=A_t\Phi_tdt+C_t\Phi_t\,dW_t,\qquad \Phi_0=I_n,\qquad \Psi_t=\Phi_t^{-1}.
\]
Both processes are continuous, and $d\Psi_t=\Psi_t(C_t^2-A_t)dt-\Psi_t C_t\,dW_t$. For $x\in\R^n$, denote by $\widetilde Y^x$ the aggregation in Step 2 for zero control and initial state $x$. Since $X^{0,x,0}_t=\Phi_t x$, Lemma~\ref{lem:dpp} gives, at every stopping time $\theta$,
\[
 \widetilde Y^x_\theta=x\T\left[\int_0^\theta\Phi_s\T Q_s\Phi_sds+\Phi_\theta\T K(\theta)\Phi_\theta\right]x .
\]
Define the symmetric matrix process $\mathcal Y$ by
\[
 \mathcal Y_{ij}(t)=\tfrac14(\widetilde Y^{e_i+e_j}_t-\widetilde Y^{e_i-e_j}_t),\qquad 1\le i,j\le n .
\]
Each entry is a difference of class-D \cad{} submartingales, and hence is a semimartingale. Polarization yields
$\mathcal Y_\theta=\int_0^\theta\Phi_s\T Q_s\Phi_sds+\Phi_\theta\T K(\theta)\Phi_\theta$.
We can therefore define
\begin{equation}\label{eq:flow}
 K_t=\Psi_t\T\left(\mathcal Y_t-\int_0^t\Phi_s\T Q_s\Phi_sds\right)\Psi_t .
\end{equation}
This is an adapted \cad{} semimartingale and satisfies $K_\theta=K(\theta)$ almost surely for every stopping time $\theta$. The bounds $-c_0I_n\le K_t\le c_1I_n$ hold simultaneously at rational times and at $T$, and hence at all times by right-continuity. Also, $K_T=G$.

To identify the coefficients, apply the Doob--Meyer decomposition to the scalar submartingales above \cite[Section 1.4]{r19} and polarize. Brownian martingale representation \cite[Section 3.4.D]{r19} gives
$d\mathcal Y_t=dA_t^{\mathcal Y}+Z_t^{\mathcal Y}dW_t$,
where $A^{\mathcal Y}$ is predictable, symmetric, and of finite variation, with $A^{\mathcal Y}_0=0$. The predictable symmetric process $Z^{\mathcal Y}$ satisfies $\int_0^T|Z^{\mathcal Y}_t|^2dt<\infty$ almost surely. Put $\widehat Z_t=\Psi_t\T Z^{\mathcal Y}_t\Psi_t$. \rev{In the product formulas, $K_{t-}$ denotes the predictable left-limit version in the Brownian integrand. In $dt$ terms either version of $K$ gives the same integral.} The product rule in \eqref{eq:flow} gives
\begin{align*}
 dK_t={}&\Psi_t\T dA^{\mathcal Y}_t\Psi_t+
 [((C_t\T)^2-A_t\T)K_t+K_t(C_t^2-A_t)+C_t\T K_t C_t-Q_t\\
 &\qquad-C_t\T\widehat Z_t-\widehat Z_tC_t]dt+
 (\widehat Z_t-C_t\T\rev{K_{t-}}-\rev{K_{t-}}C_t)dW_t .
\end{align*}
Setting
\[
 L_t=\widehat Z_t-C_t\T\rev{K_{t-}}-\rev{K_{t-}}C_t,\qquad
 \mu_t=\int_{(0,t]}\Psi_s\T dA^{\mathcal Y}_s\Psi_s-\int_0^t\RR_sds
\]
reduces this identity to \eqref{eq:semi}. The process $\mu$ is predictable and symmetric, with $\mu_0=0$. Since $\Psi$ has continuous paths on $[0,T]$, $A^{\mathcal Y}$ has finite variation, and $\int_0^T|Z^{\mathcal Y}_t|^2dt<\infty$, the displayed formulas show that $\mu$ has finite variation and
\[
 \int_0^T|L_t|^2dt<\infty\quad\Prob\text{-a.s.}\qedhere
\]
\end{proof}
\subsection{A positive matrix measure and its Schur complement}
The drift-measure argument adapts the change of variables in \cite[(4.17)--(4.19)]{r3} and its jump extensions \cite{r13,r14}; the pseudoinverse permits a singular control block here.
\begin{lemma}\label{lem:schur}
For the semimartingale in Lemma~\ref{lem:agg}, there is a positive matrix-valued measure $\Gamma$ on $(0,T]$. Write $\Gamma_t:=\Gamma((0,t])$ and $\Gamma_0:=0$. Then
\begin{equation}\label{eq:gamma}
 dK_t=-\RR_tdt+d\Gamma_t+L_t\,dW_t .
\end{equation}
Moreover, \rev{$N_t\ge0$ and $\Ran M_t\subseteq\Ran N_t$ hold $dt\otimes d\Prob$-almost everywhere}. \begin{revision}Define
\begin{equation}\label{eq:lambda}
 \Lambda_t:=\Gamma_t-\int_0^tH_sds,\qquad 0\le t\le T.
\end{equation}
Then $\Lambda(dt)$ is a finite positive semidefinite $\Sy^n$-valued random measure on $(0,T]$, and its cumulative process is predictable and \cad{} with $\Lambda_0=0$. Moreover,
\[
 \int_0^T|L_t|^2dt<\infty,\qquad
 \int_0^T\tr H_tdt<\infty,\qquad \tr\Lambda_T<\infty
 \quad\Prob\text{-a.s.}
\]
\end{revision}
\end{lemma}
\begin{proof}
\begin{revision}
For $x\in\R^n$ and $v\in\R^m$, define the signed measure
\begin{equation}\label{eq:theta}
 \Theta(dt,x,v):=x\T d\mu_t x+
 \bigl[x\T\RR_tx+2v\T M_t x+v\T N_t v\bigr]dt .
\end{equation}

\emph{Step 1. \Ito{} identity and positivity along controlled states.}
Fix $x\in\R^n$ and $v\in\R^m$, and set $X^{x,v}=X^{0,x,v}$ for the constant control $u_t=v$. The product rule applied to \eqref{eq:Y} and \eqref{eq:semi} gives
\[
 \begin{aligned}
 Y_t^{x,v}&=V(0,x)+A_t^{x,v}+\mathcal M_t^{x,v},\\
 A_t^{x,v}&=\int_{(0,t]}\Theta(ds,X_s^{x,v},v),\\
 \mathcal M_t^{x,v}&=\int_0^t\bigl[(X_s^{x,v})\T L_sX_s^{x,v}
 +2(X_s^{x,v})\T K_{s-}(C_sX_s^{x,v}+D_sv)\bigr]dW_s.
 \end{aligned}
\]
Here $A^{x,v}$ is predictable and of finite variation, while $\mathcal M^{x,v}$ is a continuous local martingale. By \eqref{eq:dpp} and the class-D bound preceding Lemma~\ref{lem:agg}, $Y^{x,v}$ is a class-D submartingale. The Doob--Meyer theorem gives a predictable increasing compensator for $Y^{x,v}$. Uniqueness of the canonical semimartingale decomposition identifies this compensator with $A^{x,v}$. Hence
\[
 \Theta(dt,X_t^{x,v},v)\ge0
 \quad\Prob\text{-a.s. as a measure on }(0,T].
\]

\emph{Step 2. Remove the state flow.}
Linearity and Lemma~\ref{lem:agg} give the invertible random affine flow
\[
 X_t^{x,v}=\Phi_t x+X_t^{0,0,v},\qquad \det\Phi_t>0.
\]
Apply Step~1 to the countable dense set $\Q^n$. For fixed $v$, after intersecting the corresponding full-probability events,
\[
 dA^{q,v}\ge0\qquad(q\in\Q^n).
\]
For each $t\in[0,T]$, the affine-flow identity, the finite variation of $\mu$, and the pathwise integrability of $\RR,M,N$ show that $x\mapsto A_t^{x,v}$ is continuous. Hence, for any $x\in\R^n$, any sequence $q_k\in\Q^n$ with $q_k\to x$, and $0\le s<t\le T$,
\[
 A_t^{x,v}-A_s^{x,v}
 =\lim_{k\to\infty}\bigl(A_t^{q_k,v}-A_s^{q_k,v}\bigr)\ge0.
\]
Thus, on one full-probability event, $dA^{x,v}\ge0$ for every $x\in\R^n$. Fix a path in this event and $0\le\varphi\in C_c^\infty(\R^n)$. Continuity of $\Phi^{\pm1}$ and compactness of $\operatorname{supp}\varphi$ bound $y$ and $x=\Phi_t^{-1}(y-X_t^{0,0,v})$ on the support of the integrand, uniformly in $t$. Finite variation of $\mu$ and pathwise integrability of $\RR,M,N$ then give
\[
 \int_{\R^n}\int_{(0,T]}\varphi(X_t^{x,v})\det\Phi_t\,
 |\Theta|(dt,X_t^{x,v},v)\,dx<\infty.
\]
The bound over $(0,T]$ permits Fubini's theorem and the change of variables $y=\Phi_t x+X_t^{0,0,v}$ as an identity of finite signed measures on $(0,T]$. Thus, on this fixed path and for every Borel set $E\subseteq(0,T]$,
\[
 \begin{aligned}
 0&\le\int_{\R^n}\int_E
 \varphi(X_t^{x,v})\det\Phi_t\,
 \Theta(dt,X_t^{x,v},v)\,dx\\
 &=\int_{\R^n}\varphi(y)\Theta(E,y,v)\,dy .
 \end{aligned}
\]
For fixed $E$ and $v$, $\Theta(E,y,v)$ is a continuous quadratic polynomial in $y$. Thus
\[
 \int_{\R^n}\varphi(y)\Theta(E,y,v)dy\ge0
 \quad(0\le\varphi\in C_c^\infty(\R^n))
 \quad\Longrightarrow\quad
 \Theta(E,y,v)\ge0\quad(y\in\R^n).
\]
For each fixed $v$, the preceding argument uses one event for all $E$ and $y$. Intersect these events over a countable dense set of $v$ and use the quadratic dependence on $(y,v)$. On the resulting event of probability one,
\[
 \Theta(dt,y,v)\ge0\quad\text{as a measure on }(0,T]
 \qquad\text{for every }(y,v)\in\R^n\times\R^m.
\]

\emph{Step 3. Lebesgue decomposition and Schur complement.}
Fix a path from the event in Step 2. The Lebesgue decomposition theorem, applied entrywise to the finite signed measure $d\mu$, gives
\[
 d\mu_t=\alpha_tdt+d\mu_t^s,
 \qquad d\mu^s\perp dt.
\]
The density may be chosen predictably by setting, entrywise,
\[
 \alpha_t=
 \begin{cases}
 \displaystyle\lim_{k\to\infty}k\bigl(\mu_t-\mu_{(t-1/k)\vee0}\bigr),&\text{if the limit is finite},\\
 0,&\text{otherwise}.
 \end{cases}
\]
These backward quotients are predictable and equal the $dt$-density almost everywhere on every finite-variation path; hence $\mu_t^s=\mu_t-\int_0^t\alpha_sds$ is predictable. By \eqref{eq:theta}, the singular and absolutely continuous parts of $\Theta(dt,y,v)$ are
\[
 y\T d\mu_t^s y,\qquad
 \bigl[y\T(\alpha_t+\RR_t)y+2v\T M_ty+v\T N_tv\bigr]dt.
\]
Their nonnegativity in Step 2, uniqueness of the Lebesgue decomposition, and a countable dense-set argument give $d\mu^s\ge0$ and
\begin{equation}\label{eq:block}
 \begin{pmatrix}\alpha_t+\RR_t&M_t\T\\M_t&N_t\end{pmatrix}\ge0
 \quad dt\otimes d\Prob\text{-a.e.}
\end{equation}
Taking the lower-right block gives $N_t\ge0$. For $z\in\ker N_t$, the quadratic form in \eqref{eq:block}, evaluated at $(y,az)$, gives
\[
 0\le y\T(\alpha_t+\RR_t)y+2a z\T M_ty
 \quad(a\in\R),
 \qquad z\T M_ty=0\quad(y\in\R^n).
\]
Hence $\Ran M_t\subseteq\Ran N_t$. Completing the square gives
\[
 y\T(\alpha_t+\RR_t)y+2v\T M_ty+v\T N_tv
 =(v+N_t^\dagger M_ty)\T N_t(v+N_t^\dagger M_ty)
 +y\T(\alpha_t+\RR_t-H_t)y,
\]
Choosing $v=-N_t^\dagger M_ty$ yields $\alpha_t+\RR_t-H_t\ge0$. Consequently,
\[
 0\le\int_0^T\tr H_tdt
 \le\int_0^T\tr(\alpha_t+\RR_t)dt<\infty.
\]
Here the last integral is finite by Lemma~\ref{lem:agg} and boundedness of the coefficients. Now set
\[
 d\Gamma_t=d\mu_t+\RR_tdt,
 \qquad d\Lambda_t=d\Gamma_t-H_tdt.
\]
\[
 d\Lambda_t=d\mu_t^s+(\alpha_t+\RR_t-H_t)dt\ge0,
 \qquad d\Gamma_t=H_tdt+d\Lambda_t\ge0.
\]
In particular, both matrix measures are finite, and
\[
 0\le\tr\Lambda_T
 =\tr\Gamma((0,T])-\int_0^T\tr H_tdt<\infty.
\]
By Lemma~\ref{lem:agg}, $\mu$ and $L$ are predictable. The adapted \cad{} process $K$ has predictable left limits, and $K_t=K_{t-}$ $dt\otimes d\Prob$-almost everywhere. Thus $N,M,\RR,H$ have predictable versions, and $\Gamma,\Lambda$ have predictable \cad{} cumulative processes. Their definitions give \eqref{eq:gamma} and \eqref{eq:lambda}.
\end{revision}
\end{proof}

\subsection{Direct estimates for indefinite matrices}
The following estimate controls the Brownian integrand and the positive finite-variation measure, including its atoms.
\begin{lemma}\label{lem:energy}
Under Assumption 1, suppose $K$ is bounded and satisfies \eqref{eq:gamma} with $\Gamma(dt)\ge0$ and \rev{predictable $L$ satisfying $\int_0^T|L_t|^2dt<\infty$ almost surely on the full closed time interval}. Then
\begin{equation}\label{eq:energy}
 \sup_\tau\left\|\E_\tau\int_\tau^T|L_t|^2dt\right\|_\infty+
 \sup_\tau\|\E_\tau\tr\Gamma((\tau,T])\|_\infty\le c ,
\end{equation}
where $c$ depends only on $T$, the coefficient bounds, and the bound for $K$. In addition, $\tr\Gamma_T\in L^p(\Omega)$ for every finite $p\ge1$.
\end{lemma}
\begin{proof}
Choose a deterministic $b$ such that $U=K+bI_n\ge I_n$. For a fixed stopping time $\tau$, use
\[
 \rho_j=T\wedge\inf\left\{t\ge\tau:\int_\tau^t|L_s|^2ds\ge j\right\},\qquad j\ge1 .
\]
Since $U$ is bounded, the stochastic integral stopped at $\rho_j$ is square integrable. For $\rho=\rho_j$, \Ito's formula gives
\begin{equation}\label{eq:shift}
\begin{aligned}
 |U_\rho|^2-|U_\tau|^2={}&-2\int_\tau^\rho\ip{U_{t-}}{\RR_t}dt+2\int_{(\tau,\rho]}\ip{U_{t-}}{\Gamma(dt)}+\int_\tau^\rho |L_t|^2dt\\
 &+2\int_\tau^\rho\ip{U_{t-}}{L_t\,dW_t}+\sum_{\tau<t\le\rho}|\Delta K_t|^2 .
\end{aligned}
\end{equation}
Both the measure term and the jump sum are nonnegative, and $\ip{U_{t-}}{\Gamma(dt)}\ge\tr\Gamma(dt)$. Since
\[
 |\RR_t|\le c(1+|L_t|),\qquad 2|\ip U\RR|\le c+\tfrac12 |L|^2 ,
\]
conditional expectation and absorption give
\[
 \tfrac12\E_\tau\int_\tau^\rho |L_t|^2dt+2\E_\tau\tr\Gamma((\tau,\rho])\le c.
\]
The nonnegative measure and jump terms in this identity are integrable at $\rho_j$: their sum equals integrable bounded endpoint terms, a drift controlled by $\int_\tau^{\rho_j}(1+|L_t|)dt$, and a square-integrable martingale. The pathwise finiteness of $\int_0^T|L_t|^2dt$ implies $\rho_j=T$ eventually on each path. Conditional Fatou proves both bounds in \eqref{eq:energy}, including any atom at $T$.
To obtain higher moments, put $A_\tau^{(r)}=\int_\tau^T(|L_t|^2\wedge r)dt$ for integers $r\ge1$. For integers $k\ge1$, the pathwise identity
\[
 (A_\tau^{(r)})^k=k\int_\tau^T(|L_t|^2\wedge r)(A_t^{(r)})^{k-1}dt
\]
and conditional Fubini allow induction. The case $k=1$ follows from \eqref{eq:energy}; if the bound holds at order $k-1$, then
\[
 \E_\tau(A_\tau^{(r)})^k
 =k\E_\tau\int_\tau^T(|L_t|^2\wedge r)\E_t[(A_t^{(r)})^{k-1}]dt
 \le k!c^{k-1}\E_\tau A_\tau^{(r)}\le k!c^k .
\]
Monotone convergence as $r\to\infty$ and conditional Jensen yield all finite moments of $\int_0^T|L_t|^2dt$. Finally,
$\Gamma_T=K_T-K_0+\int_0^T\RR_tdt-\int_0^TL_t\,dW_t$
and the Burkholder--Davis--Gundy inequality give $\E|\Gamma_T|^p<\infty$ for every finite $p\ge1$. Positivity makes its norm equivalent to its trace.
\end{proof}
For every bounded generalized solution, \eqref{eq:pathfinite} makes $\Gamma(dt)=H_tdt+\Lambda(dt)$ a finite positive matrix measure, and \eqref{eq:bsre} has the form \eqref{eq:gamma}. Lemma~\ref{lem:energy} therefore gives \eqref{eq:BMO} for every such solution, including the value solution constructed in \eqref{eq:lambda}.

\section{Verification, uniqueness, and elimination of the measure}
\begin{prop}\label{prop:ver}
Under Assumption 1, every bounded generalized solution satisfies, for all $\tau\le\sigma$, $\xi\in L^2(\F_\tau;\R^n)$, and $u\in\U_{\tau,\sigma}$,
\begin{equation}\label{eq:verify}
 \E_\tau\left[\int_\tau^\sigma\ell_t(X_t,u_t)dt+X_\sigma\T K_\sigma X_\sigma\right]-\xi\T K_\tau\xi=\mathcal D_{\tau,\sigma}(\xi,u)<\infty .
\end{equation}
In particular, $\xi\T K_\tau\xi\le V(\tau,\xi)$.
\end{prop}
\begin{proof}
Using the pathwise finiteness in \eqref{eq:pathfinite}, apply \Ito's formula to $X\T KX$. Since $X$ is continuous,
\begin{align*}
 d(X_t\T K_tX_t)={}&X_t\T dK_t X_t+2X_t\T\rev{K_{t-}}dX_t\\
 &+(C_tX_t+D_tu_t)\T K_t(C_tX_t+D_tu_t)dt+2X_t\T L_t(C_tX_t+D_tu_t)dt .
\end{align*}
Substitute \eqref{eq:bsre} and collect the running-cost terms. The pure-state coefficient is $H$, the mixed coefficient is $M$, and the control coefficient is $N$. The range condition gives $NF=M$ and $F\T NF=H$, so
\[
 X\T HX+2u\T MX+u\T Nu=(u+FX)\T N(u+FX).
\]
Consequently,
\begin{equation}\label{eq:costdiff}
\begin{aligned}
 d(X_t\T K_tX_t)+\ell_t(X_t,u_t)dt
 &=X_t\T d\Lambda_t X_t+(u_t+F_tX_t)\T N_t(u_t+F_tX_t)dt+\beta_t\,dW_t,\\
 \beta_t&=X_t\T L_tX_t+2X_t\T\rev{K_{t-}}(C_tX_t+D_tu_t).
\end{aligned}
\end{equation}
All finite-variation terms on the right are nonnegative. Pathwise, boundedness of $K,C,D$ gives
\[
 \int_\tau^\sigma |\beta_t|^2dt\le c\sup_{\tau\le t\le\sigma}|X_t|^4\left(1+\int_\tau^\sigma|L_t|^2dt\right)+
 c\sup_{\tau\le t\le\sigma}|X_t|^2\int_\tau^\sigma|u_t|^2dt<\infty .
\]
Set $\rho_j=\sigma\wedge\inf\{t\ge\tau:\int_\tau^t|\beta_s|^2ds\ge j\}$. The stopped stochastic integral is square integrable. The other terms on the left of \eqref{eq:costdiff} are integrable, so the stopped nonnegative residual is integrable as well. Conditional expectation gives \eqref{eq:verify} with $\sigma$ replaced by $\rho_j$. These stopping times increase and equal $\sigma$ eventually on each path, retaining a possible atom at $\sigma$. The left-hand side converges in $L^1$ because its stopped terms are dominated by
\[
 c\left(\sup_{\tau\le t\le\sigma}|X_t|^2+\int_\tau^\sigma|u_t|^2dt\right)\in L^1 .
\]
Monotone convergence applies to the right-hand side. This proves both the identity and integrability. Taking $\sigma=T$ and then the essential infimum gives the lower bound for the value.
\end{proof}

\begin{proof}[Completion of the proof of Theorem~\ref{th:main}]
\emph{Existence.} Lemmas~\ref{lem:dpp}--\ref{lem:energy} construct a bounded generalized solution representing the value and satisfying \eqref{eq:BMO}. For this solution, Proposition~\ref{prop:ver}, the value representation, and dynamic programming \eqref{eq:dpp} give
\[
 \essinf_{u\in\U_{\tau,\sigma}}\mathcal D_{\tau,\sigma}(\xi,u)
 =\essinf_{u\in\U_{\tau,\sigma}}\E_\tau\left[\int_\tau^\sigma\ell_t(X_t,u_t)dt+V(\sigma,X_\sigma)\right]-V(\tau,\xi)=0.
\]
Thus the constructed solution satisfies \eqref{eq:compat}.

\emph{Value representation for any compatible solution.} Let $(\widetilde K,\widetilde L,\widetilde\Lambda)$ be any bounded generalized solution satisfying \eqref{eq:compat}, and denote its residual by $\widetilde{\mathcal D}$. Proposition~\ref{prop:ver} applies to this solution. Taking $\sigma=T$ and using $\widetilde K_T=G$ gives, for every admissible $u$,
\[
 J(\tau,\xi;u)-\xi\T\widetilde K_\tau\xi=\widetilde{\mathcal D}_{\tau,T}(\xi,u).
\]
Taking the essential infimum and then using the compatibility condition yields
\[
 V(\tau,\xi)-\xi\T\widetilde K_\tau\xi=\essinf_{u\in\U_{\tau,T}}\widetilde{\mathcal D}_{\tau,T}(\xi,u)=0 .
\]
Thus every compatible solution represents the value through \eqref{eq:value}.

\emph{Uniqueness.} For two bounded generalized solutions satisfying \eqref{eq:compat}, the preceding step identifies both quadratic forms with $V$. Polarization at rational times and at $T$, followed by right-continuity, implies $K^1=K^2$ indistinguishably. Subtracting their equations shows that $\int_0^t(L^1_s-L^2_s)dW_s$ is a continuous local martingale of finite variation. More explicitly, since $\RR$ is affine in its second argument, subtraction gives
\begin{align*}
 \int_0^t(L^1_s-L^2_s)dW_s={}&\int_0^t[C_s\T(L_s^1-L_s^2)+(L_s^1-L_s^2)C_s]ds\\
 &-\int_0^t(H_s^1-H_s^2)ds-(\Lambda_t^1-\Lambda_t^2).
\end{align*}
The right-hand side has finite variation by \eqref{eq:pathfinite} and the pathwise integrability of $L^1,L^2$. The sum of the quadratic variations of the entries on the left is therefore zero: $\int_0^T|L^1_s-L^2_s|^2ds=0$ almost surely. Thus $L^1=L^2$ almost everywhere. Their Schur terms $H^1,H^2$ agree, and the displayed identity gives $\Lambda^1=\Lambda^2$.
\end{proof}

The dynamic programming compatibility condition \eqref{eq:compat} specifies the class in which uniqueness holds. For instance, in the uncontrolled scalar problem $dX=0$, $Q=G=1$, $R=S=0$, every $a\in[0,1]$ gives a bounded generalized solution
\[
 K_t^{(a)}=1+(1-a)(T-t),\qquad L^{(a)}=0,\qquad d\Lambda^{(a)}=a\,dt .
\]
Only $a=0$ satisfies \eqref{eq:compat} and represents the value. For $x\ne0$ and \rev{deterministic} $\tau<\sigma$, the other solutions have residual $a(\sigma-\tau)x^2$. \rev{For stopping times the residual is $a x^2\E_\tau(\sigma-\tau)$.}

\begin{theorem}\label{th:local}
Let $(K,L,\Lambda)$ be the solution in Theorem~\ref{th:main}. If $\tau\le\sigma$ are stopping times and, for a deterministic $\delta>0$,
\begin{equation}\label{eq:localpos}
 N_t\ge\delta I_m\qquad dt\otimes d\Prob\text{-a.e. on }\{\tau<t<\sigma\},
\end{equation}
then $\Lambda((\tau,\sigma])=0$ almost surely. In particular, global uniform positivity of $N$ implies $\Lambda=0$ and continuity of $K$.
\end{theorem}
\begin{proof}
\emph{Step 1. Closed-loop transformation and the vanishing residual.}
On the interval, $F=N^{-1}M$. By \eqref{eq:pathfinite} and \eqref{eq:localpos},
\begin{equation}\label{eq:Fbound}
 \int_\tau^\sigma|F_t|^2dt\le\delta^{-1}\int_\tau^\sigma\tr H_tdt<\infty .
\end{equation}
Fix a deterministic vector $x$. By \eqref{eq:compat} and the pasting argument of Lemma~\ref{lem:dpp}, Step~1, choose controls $u^j$ with $\mathcal D_{\tau,\sigma}(x,u^j)\downarrow0$ almost surely and $0\le\mathcal D_{\tau,\sigma}(x,u^j)\le\mathcal D_{\tau,\sigma}(x,0)\in L^1$. Set $X^j=X^{\tau,x,u^j}$ and $v^j=u^j+FX^j$. Dominated convergence and \eqref{eq:localpos} give
\begin{equation}\label{eq:vanish}
 \E\int_\tau^\sigma |v^j_t|^2dt\longrightarrow0,\qquad
 \E\int_{(\tau,\sigma]}(X^j_t)\T\Lambda(dt)X^j_t\longrightarrow0.
\end{equation}
\emph{Step 2. Stability of the closed-loop state.}
Let $A^F=A-BF$, $C^F=C-DF$, and let $\Phi^F$ be the fundamental matrix starting at $I_n$ at $\tau$ for $(A^F,C^F)$. \rev{Use $\ind_{(\tau,\sigma]}F$ as the extension of the gain and stop the forward and inverse equations outside $(\tau,\sigma]$.} Boundedness of the original coefficients and \eqref{eq:Fbound} give
\[
 \int_\tau^\sigma(|A_t^F|+|C_t^F|^2)dt\le c\left(1+\int_\tau^\sigma |F_t|^2dt\right)<\infty .
\]
\begin{revision}
Stop first when $\int_\tau^t(|A_s^F|+|C_s^F|^2)ds$ reaches an integer $k$. On this stopped interval one can partition at successive increases of size $\eta$ of the same continuous clock. The number of subintervals is at most $1+\lceil k/\eta\rceil$. On each, the integral equation for the forward flow is a contraction in the expected squared supremum norm for sufficiently small $\eta$: the drift and martingale terms have bounds $2\eta^2$ and $8\eta$ times the squared norm of a difference. The inverse equation below has the same bounds up to a fixed factor since $|(C^F)^2-A^F|\le |C^F|^2+|A^F|$. Patching by uniqueness constructs continuous solutions up to the stop. For almost every path these stops equal $\sigma$ for all sufficiently large $k$, giving both flows through the right endpoint.
\end{revision}
\rev{The inverse equation is}
\[
 d\Psi^F_t=\Psi^F_t((C^F_t)^2-A^F_t)dt-\Psi^F_tC^F_t\,dW_t,\qquad \Psi^F_\tau=I_n.
\]
The product rule gives $d(\Psi^F\Phi^F)=0$, proving invertibility. \rev{Let $\bar X=\Phi^F x$ be the state for which the completed-square integrand vanishes.} Substituting $u^j=-FX^j+v^j$ into the state equation gives
\[
 dX^j_t=(A^F_tX^j_t+B_tv^j_t)dt+(C^F_tX^j_t+D_tv^j_t)dW_t .
\]
The covariation of $\Psi^F$ with $Dv^j\,dW$ contributes $-\Psi^F C^F Dv^jdt$. Consequently,
\begin{equation}\label{eq:variation}
 \Psi^F_t(X^j_t-\bar X_t)=
 \int_\tau^t\Psi^F_s(B_s-C^F_sD_s)v^j_sds+
 \int_\tau^t\Psi^F_sD_sv^j_s\,dW_s .
\end{equation}
For an integer $r>2\sqrt n$, define
\[
 \rho_r=\sigma\wedge\inf\left\{t\ge\tau:|\Phi^F_t|+|\Psi^F_t|+\int_\tau^t|F_s|^2ds\ge r\right\}.
\]
On $[\tau,\rho_r]$, boundedness of $B,D,C$ implies
\[
 \int_\tau^{\rho_r}|\Psi^F_s(B_s-C^F_sD_s)|^2ds\le c_r,\qquad |\Psi_s^F D_s|\le c_r .
\]
Hence Cauchy--Schwarz and the martingale maximal inequality applied separately to \eqref{eq:variation} give
\begin{align*}
 \E\sup_{\tau\le t\le\rho_r}\left|\int_\tau^t\Psi^F_s(B_s-C^F_sD_s)v^j_sds\right|^2
 &\le c_r\E\int_\tau^\sigma|v^j_s|^2ds,\\
 \E\sup_{\tau\le t\le\rho_r}\left|\int_\tau^t\Psi^F_sD_sv^j_s\,dW_s\right|^2
 &\le4\E\int_\tau^{\rho_r}|\Psi_s^F D_sv_s^j|^2ds\le c_r\E\int_\tau^\sigma|v^j_s|^2ds .
\end{align*}
Multiplication by the bounded stopped flow yields
\[
 \E\sup_{\tau\le t\le\sigma\wedge\rho_r}|X^j_t-\bar X_t|^2\le c_r\E\int_\tau^\sigma|v_t^j|^2dt\longrightarrow0.
\]
\emph{Step 3. Pass to the measure integral.}
Set $\rho_r=\tau$ for the finitely many integers $1\le r\le2\sqrt n$. Choose a subsequence $j_k$ such that
\[
 \E\int_{(\tau,\sigma]}(X_t^{j_k})\T\Lambda(dt)X_t^{j_k}
 +\sum_{r=1}^k\E\sup_{\tau\le t\le\sigma\wedge\rho_r}|X^{j_k}_t-\bar X_t|^2\le2^{-3k}.
\]
Markov's inequality and Borel--Cantelli give convergence of the first integral to zero and uniform convergence of $X^{j_k}$ to $\bar X$ on every stopped interval, almost surely. Since $\rho_r=\sigma$ eventually on each path, the convergence is uniform on $[\tau,\sigma]$. The finite measure $\tr\Lambda$ satisfies
\begin{align*}
 &\left|\int_{(\tau,\sigma]}(X_t^{j_k})\T\Lambda(dt)X_t^{j_k}
             -\int_{(\tau,\sigma]}\bar X_t\T\Lambda(dt)\bar X_t\right|\\
 &\qquad\le\sup_t|X_t^{j_k}-\bar X_t|(\sup_t|X_t^{j_k}|+\sup_t|\bar X_t|)\,\tr\Lambda((\tau,\sigma])\longrightarrow0.
\end{align*}
\emph{Step 4. Remove the closed-loop flow.}
Consequently, $\int_{(\tau,\sigma]}x\T(\Phi_t^F)\T\Lambda(dt)\Phi_t^F x=0$ almost surely. Apply this to the coordinate vectors and sum. Since $\Psi^F=(\Phi^F)^{-1}$ is continuous,
\[
 0=\int_{(\tau,\sigma]}\tr\big((\Phi_t^F)\T\Lambda(dt)\Phi_t^F\big)
 \ge\frac{\tr\Lambda((\tau,\sigma])}{\displaystyle\sup_{\tau\le t\le\sigma}|\Psi_t^F|^2}\ge0.
\]
The denominator is finite and positive, so $\Lambda((\tau,\sigma])=0$, including the right endpoint.
\end{proof}

\begin{cor}\label{cor:att}
Let $(K,L,\Lambda)$ be the solution of Theorem~\ref{th:main}. For every stopping time $\tau$, every $\xi\in L^2(\F_\tau;\R^n)$, and every $u\in\U_{\tau,T}$, the control $u$ is optimal at $(\tau,\xi)$ if and only if
\begin{equation}\label{eq:att}
 N_t(u_t+F_tX_t)=0\quad dt\otimes d\Prob\text{-a.e.},\qquad
 \int_{(\tau,T]}X_t\T\Lambda(dt)X_t=0\quad\Prob\text{-a.s.}
\end{equation}
Equivalently, $u=-FX+v$ with $v_t\in\ker N_t$ and the stated measure condition.
\end{cor}
\begin{proof}
By \eqref{eq:verify}, the optimality gap is the conditional expectation of two nonnegative terms. It is zero exactly when both terms vanish almost surely. For $N\ge0$, $y\T Ny=0$ is equivalent to $Ny=0$.
\end{proof}
\section{Regularization and attainability}
For $0<\eps\le1$ set
\begin{equation}\label{eq:penalty}
 J^\eps(\tau,\xi;u)=J(\tau,\xi;u)+\eps\E_\tau\int_\tau^T|u_t|^2dt,\qquad V^\eps=\essinf_u J^\eps .
\end{equation}
Assumption 2 and the zero control give $V(\tau,0)=0$, so $J(\tau,0;u)\ge0$ for every admissible $u$. Hence
\[
 J^\eps(\tau,0;u)=J(\tau,0;u)+\eps\E_\tau\int_\tau^T|u_t|^2dt\ge\eps\E_\tau\int_\tau^T|u_t|^2dt.
\]
For each fixed $\eps>0$, the quadratic part of $u\mapsto\E J^\eps(\tau,\xi;u)$ is independent of $\xi$ and has the positive lower-bound coefficient $\eps$ displayed above. The functional is therefore uniformly convex. The uniform-convexity theorem of Sun, Xiong, and Yong \rev{\cite[Corollary 5.7 and Theorem 6.1]{r5}} applies to $R+\eps I_m$ and gives a continuous value matrix $K^\eps$ and a martingale coefficient $L^\eps$. The bounded coefficients here satisfy its integrability hypotheses. With convexity constant $\eps$, \cite[Lemma 6.6]{r5} gives
\begin{align}
 N_t^\eps&=R_t+\eps I_m+D_t\T K_t^\eps D_t\ge\eps I_m,\qquad M_t^\eps=M_t(K_t^\eps,L_t^\eps),\label{eq:penN}\\
 H_t^\eps&=(M_t^\eps)\T(N_t^\eps)^{-1}M_t^\eps,\notag\\
 dK_t^\eps&=-\RR_t(K_t^\eps,L_t^\eps)dt+H_t^\eps dt+L_t^\eps dW_t,\qquad K_T^\eps=G.\label{eq:penK}
\end{align}
For fixed $\tau$, the bounded coefficients and linear state equation give a bounded self-adjoint operator $\rev{\mathsf A_\tau}$ on $\U_{\tau,T}$ and a bounded linear map $f_\tau:L^2(\F_\tau;\R^n)\to\U_{\tau,T}$. With $I_{\U_{\tau,T}}$ denoting the identity operator on $\U_{\tau,T}$, the expected cost has the form
\[
 \E J^\eps(\tau,\xi;u)=\ip{(\rev{\mathsf A_\tau}+\eps I_{\U_{\tau,T}})u}{u}+2\ip{f_\tau(\xi)}u+\E J(\tau,\xi;0).
\]
Here the inner product and norm $\|\cdot\|_2$ are those of $\U_{\tau,T}$. The zero-state inequality gives $\rev{\mathsf A_\tau}\ge0$. Hence the unique minimizer, denoted by $u^{\eps,\xi}$, satisfies
\[
 u^{\eps,\xi}=-(\rev{\mathsf A_\tau}+\eps I_{\U_{\tau,T}})^{-1}f_\tau(\xi),\qquad
 \|u^{\eps,\xi}-u^{\eps,\xi'}\|_2\le\frac{c}{\eps}(\E|\xi-\xi'|^2)^{1/2},\quad \xi,\xi'\in L^2(\F_\tau;\R^n).
\]
The expectation identity in Step 1 of Lemma~\ref{lem:dpp}, applied to the regularized cost, gives
\[
 \E J^\eps(\tau,\xi;u^{\eps,\xi})
 =\inf_{u\in\U_{\tau,T}}\E J^\eps(\tau,\xi;u)
 =\E V^\eps(\tau,\xi).
\]
Since $J^\eps(\tau,\xi;u^{\eps,\xi})\ge V^\eps(\tau,\xi)$ almost surely, equality holds almost surely. We identify its value and feedback at arbitrary stopping times using the preceding construction. Since $V^\eps\ge V$, Lemmas~\ref{lem:dpp}--\ref{lem:agg} apply to the regularized problem and give a bounded \cad{} aggregation of its value matrices. At every deterministic time this aggregation agrees with $K^\eps$ by \rev{\cite[Corollary 5.7 and Theorem 6.1]{r5}}. Equality at rational times and at $T$, followed by right-continuity, makes the two processes indistinguishable. Hence, for every stopping time $\tau$ and $\xi\in L^2(\F_\tau;\R^n)$,
\[
 V^\eps(\tau,\xi)=\xi\T K_\tau^\eps\xi.
\]
Let $X^{\eps,\xi}$ be the state associated with $u^{\eps,\xi}$ and put $F^\eps=(N^\eps)^{-1}M^\eps$. Proposition~\ref{prop:ver}, applied with control weight $R+\eps I_m$ to $(K^\eps,L^\eps,0)$, gives
\[
 0=J^\eps(\tau,\xi;u^{\eps,\xi})-\xi\T K_\tau^\eps\xi
 =\E_\tau\int_\tau^T(u_t^{\eps,\xi}+F_t^\eps X_t^{\eps,\xi})\T N_t^\eps(u_t^{\eps,\xi}+F_t^\eps X_t^{\eps,\xi})dt .
\]
Since $N^\eps\ge\eps I_m$, this proves $u^{\eps,\xi}=-F^\eps X^{\eps,\xi}$ almost everywhere on $(\tau,T]$.

\begin{theorem}\label{th:reg}
Under Assumptions 1--2, for every stopping time $\tau$, \rev{and every fixed deterministic sequence $\eps_j\downarrow0$,}
\begin{equation}\label{eq:Klimit}
 \rev{K_\tau^{\eps_j}\downarrow K_\tau\quad\text{almost surely},\qquad
 K_\tau^\eps\longrightarrow K_\tau\quad\text{in }L^p(\Omega)\ (\eps\downarrow0),\quad 1\le p<\infty .}
\end{equation}
Furthermore,
\begin{equation}\label{eq:Llimit}
 L^\eps\rightharpoonup L\qquad\text{in }L^2_{\FF}(0,T;\Sy^n).
\end{equation}
For every deterministic continuous $\varphi:[0,T]\to\Sy^n$,
\begin{equation}\label{eq:Hlimit}
 \int_0^T\ip{\varphi(t)}{H_t^\eps}dt\rightharpoonup
 \int_0^T\ip{\varphi(t)}{H_t}dt+\int_{(0,T]}\ip{\varphi(t)}{\Lambda(dt)}
 \qquad\text{in }L^2(\Omega).
\end{equation}
For every $\xi\in L^2(\F_\tau;\R^n)$, let $u^\eps:=u^{\eps,\xi}$ be the minimizer of \eqref{eq:penalty} at $(\tau,\xi)$. Then
\begin{equation}\label{eq:gap}
 0\le J(\tau,\xi;u^\eps)-V(\tau,\xi)\le V^\eps(\tau,\xi)-V(\tau,\xi)\longrightarrow0
\end{equation}
\rev{in $L^1$ as $\eps\downarrow0$ and almost surely along every fixed deterministic sequence $\eps_j\downarrow0$.} The conditional expectation of each nonnegative integral in \eqref{eq:res}, with $\sigma=T$, also tends to zero in these senses.
\end{theorem}
\begin{proof}
\begin{revision}
\emph{Step 1. Convergence of the penalized value matrices.}
Fix $\tau,\xi$ and a deterministic sequence $\eps_j\downarrow0$. On a common full-probability event the penalized values along this sequence decrease to some $\bar V\ge V$. For every fixed admissible $u$ and every $j$,
\[
 V^{\eps_j}(\tau,\xi)\le J(\tau,\xi;u)+\eps_j\E_\tau\int_\tau^T|u_t|^2dt .
\]
The conditional energy is finite almost surely. Thus $\bar V\le J(\tau,\xi;u)$ almost surely for each $u$, so $\bar V\le V$ by the definition of the essential infimum. Apply this argument simultaneously to the countable rational state vectors. The resulting quadratic-form comparisons and polarization give the almost sure Loewner limit in \eqref{eq:Klimit} for this sequence. The bounds in \eqref{eq:bounds} are uniform in $\eps$, since zero control has no penalty. Domination yields strong $L^p(\Omega)$ convergence. This norm limit holds for the full parameter: for $0<\eps\le1/j$ the value representation implies $0\le K^\eps_\tau-K_\tau\le K_\tau^{1/j}-K_\tau$ almost surely for this fixed pair of parameters. Trace domination gives the claimed norm convergence. Applying the deterministic-time assertion and integrating yields $K^\eps\to K$ in $L^p(dt\otimes d\Prob)$ for every finite $p$.
\end{revision}
\emph{Step 2. Uniform estimates and weak compactness.}
Write $\Gamma_t^\eps=\int_0^t H_s^\eps ds$. Lemma~\ref{lem:energy}, applied to \eqref{eq:penK}, gives
\begin{equation}\label{eq:unif}
 \sup_{0<\eps\le1}\left\|\int L^\eps\,dW\right\|_{\mathrm{BMO}}<\infty,\qquad
 \sup_{0<\eps\le1}\E(\tr\Gamma_T^\eps)^p<\infty\qquad(1\le p<\infty).
\end{equation}
Take a weakly convergent subsequence $L^{\eps_j}\rightharpoonup\bar L$ in $L^2$. Define
\begin{equation}\label{eq:barg}
 \bar\Gamma_t=K_t-K_0+\int_0^t\RR_s(K_s,\bar L_s)ds-\int_0^t\bar L_s\,dW_s .
\end{equation}
For each deterministic $t$, the integrated equation \eqref{eq:penK} implies $\Gamma_t^{\eps_j}\rightharpoonup\bar\Gamma_t$ in $L^2(\Omega)$. To see each term, split the drift difference into
\begin{align*}
 &\RR_s(K_s^{\eps_j},L_s^{\eps_j})-\RR_s(K_s,\bar L_s)\\
 &\quad=A_s\T(K_s^{\eps_j}-K_s)+(K_s^{\eps_j}-K_s)A_s+C_s\T(K_s^{\eps_j}-K_s)C_s\\
 &\qquad+C_s\T(L_s^{\eps_j}-\bar L_s)+(L_s^{\eps_j}-\bar L_s)C_s .
\end{align*}
The terms involving $K^{\eps_j}-K$ have time integrals converging strongly in $L^2(\Omega)$ by boundedness of $A,C$ and strong convergence in $L^2(dt\otimes d\Prob)$. For a predictable square-integrable matrix process $Z$,
\begin{align*}
 \left\|\int_0^t(C_s\T Z_s+Z_sC_s)ds\right\|_{L^2(\Omega)}
 &\le 2\|C\|_\infty\sqrt T\|Z\|_{L^2(dt\otimes d\Prob)},\\
 \left\|\int_0^t Z_s\,dW_s\right\|_{L^2(\Omega)}^2&=\E\int_0^t|Z_s|^2ds .
\end{align*}
Both maps are bounded and linear, hence preserve weak convergence. Together with strong convergence of the endpoint matrices, these facts prove the asserted weak convergence of $\Gamma_t^{\eps_j}$.

\emph{Step 3. Identify the limiting matrix measure.}
For rational $s<t$, and also for $t=T$, the increments $\Gamma_t^{\eps_j}-\Gamma_s^{\eps_j}$ are positive semidefinite. For every $A\in\F_T$ and deterministic $a\in\R^n$, weak convergence gives
\[
 \E[\ind_Aa\T(\bar\Gamma_t-\bar\Gamma_s)a]=\lim_j\E[\ind_Aa\T(\Gamma_t^{\eps_j}-\Gamma_s^{\eps_j})a]\ge0.
\]
Testing events and rational vectors proves $\bar\Gamma_t-\bar\Gamma_s\ge0$ almost surely. The process in \eqref{eq:barg} is \cad{}. A common null set for rational pairs and right-continuity show that it is increasing in matrix order on $[0,T]$, including $T$. For every partition $\pi=(t_i)$,
\[
 \sum_i|\bar\Gamma_{t_i}-\bar\Gamma_{t_{i-1}}|\le\sum_i\tr(\bar\Gamma_{t_i}-\bar\Gamma_{t_{i-1}})=\tr\bar\Gamma_T<\infty .
\]
Thus $\bar\Gamma$ has finite variation. Subtracting the integrated form of \eqref{eq:gamma} from \eqref{eq:barg} gives
\[
 \int_0^t(\bar L_s-L_s)dW_s=\int_0^t[C_s\T(\bar L_s-L_s)+(\bar L_s-L_s)C_s]ds-(\bar\Gamma_t-\Gamma_t).
\]
The right-hand side has finite variation. The left-hand side is a continuous local martingale, so its quadratic variation vanishes and $\bar L=L$. The identity then gives $\bar\Gamma=\Gamma$.

To pass from subsequences to the full family, suppose \eqref{eq:Llimit} failed. There would be a fixed predictable $Z\in L^2$, a number $a>0$, and $\eps_j\downarrow0$ such that
\[
 \left|\E\int_0^T\ip{Z_s}{L_s^{\eps_j}-L_s}ds\right|\ge a .
\]
The uniform $L^2$ bound provides a weakly convergent subsubsequence. Its limit must be $L$ by the preceding argument, contradicting the displayed inequality. This proves \eqref{eq:Llimit}.

\emph{Step 4. Test the measure limit and the control gap.}
For $\varphi\in C^1([0,T];\Sy^n)$, integration by parts gives
\begin{equation}\label{eq:ibp}
\begin{aligned}
 \int_0^T\ip{\varphi}{H^\eps}dt
 &=\ip{\varphi(T)}G-\ip{\varphi(0)}{K^\eps_0}-\int_0^T\ip{\varphi'}{K^\eps}dt\\
 &\quad+\int_0^T\ip{\varphi}{\RR(K^\eps,L^\eps)}dt-\int_0^T\ip{\varphi}{L^\eps dW}.
\end{aligned}
\end{equation}
Every term has the claimed strong or weak $L^2$ limit by the bounded linear-map argument above. The limiting identity is integration by parts in \eqref{eq:gamma}, whose positive measure is $\Gamma(dt)=H_tdt+\Lambda(dt)$. For continuous $\varphi$, choose $\varphi_k\in C^1([0,T];\Sy^n)$ with $\|\varphi_k-\varphi\|_\infty\to0$. The bound
\[
 \left\|\int\ip{\varphi-\varphi_k}{\Gamma^\eps(dt)}\right\|_{L^2(\Omega)}
 \le\|\varphi-\varphi_k\|_\infty\|\tr\Gamma_T^\eps\|_{L^2(\Omega)}
\]
is uniform in $\eps$; the same bound holds for $\Gamma$. For each $\zeta\in L^2(\Omega)$, first send $\eps\downarrow0$ with $k$ fixed, and then $k\to\infty$, to obtain
\[
 \lim_{\eps\downarrow0}\E\left[\zeta\int\ip{\varphi}{\Gamma^\eps(dt)}\right]
 =\E\left[\zeta\int\ip{\varphi}{\Gamma(dt)}\right].
\]
This is precisely \eqref{eq:Hlimit}. Optimality of $u^\eps$ proves \eqref{eq:gap}. \rev{For a fixed sequence, its upper bound tends to zero almost surely by \eqref{eq:Klimit}. For the full $L^1$ limit, dominate it by $(c_0+c_1)|\xi|^2$ and use the order bound at $1/j$ whenever $\eps\le1/j$.} The two nonnegative residuals sum to the gap by \eqref{eq:verify}; each is bounded by that gap.
\end{proof}
The topology in \eqref{eq:Hlimit} tests the displayed random variables against every fixed element of $L^2(\Omega)$. Thus it identifies the compensating measure on the original probability space.

The following criterion is the random-coefficient counterpart of the regularization characterization in \cite[Theorem 6.2]{r6}. We give its proof on the conditional control space and identify the minimum-norm limit.
\begin{prop}\label{prop:penatt}
Fix $(\tau,\xi)$ under Assumptions 1--2, and write $u^\eps:=u^{\eps,\xi}$. An ordinary optimal control exists if and only if the regularized minimizers are bounded in $\U_{\tau,T}$ as $\eps\downarrow0$. In that case they converge strongly to the unique optimal control of minimum $L^2$ norm. \rev{If the value is unattained, then $\|u^\eps\|_2\to\infty$ as $\eps\downarrow0$.}
\end{prop}
\begin{proof}
On the real Hilbert space $\U_{\tau,T}$, write $j(u)=\E J(\tau,\xi;u)$. The quadratic representation preceding Theorem~\ref{th:reg}, with $\mathsf A_\tau\ge0$, shows that $j$ is convex and weakly lower semicontinuous. If a subsequence $u^{\eps_j}$ is bounded, pass to a further subsequence converging weakly to $\hat u$. Theorem~\ref{th:reg} and weak lower semicontinuity give
\[
 j(\hat u)\le\liminf_j j(u^{\eps_j})=\inf j .
\]
By the expectation identity in Step 1 of Lemma~\ref{lem:dpp}, $\inf j=\E V(\tau,\xi)$. Thus $j(\hat u)=\E V(\tau,\xi)$, and the nonnegative random variable $J(\tau,\xi;\hat u)-V(\tau,\xi)$ has zero expectation. Hence $J(\tau,\xi;\hat u)=V(\tau,\xi)$ almost surely. \rev{This proves the divergence assertion: a failure of divergence would supply just such a bounded subsequence.}

Conversely, for any minimizer $v$, regularized optimality gives
\[
 j(u^\eps)+\eps\|u^\eps\|_2^2\le j(v)+\eps\|v\|_2^2,\qquad \|u^\eps\|_2\le\|v\|_2 .
\]
The minimizer set is closed and convex and therefore has a unique minimum-norm element $u^\circ$. Every weak cluster point minimizes $j$ and has norm at most $\|u^\circ\|_2$, so equals $u^\circ$. Weak convergence and
$\|u^\circ\|_2\le\liminf_{\eps\downarrow0}\|u^\eps\|_2\le\limsup_{\eps\downarrow0}\|u^\eps\|_2\le\|u^\circ\|_2$
imply norm convergence. Finally, the Hilbert-space identity
\[
 \|u^\eps-u^\circ\|_2^2=\|u^\eps\|_2^2+\|u^\circ\|_2^2-2\ip{u^\eps}{u^\circ}\longrightarrow0
\]
proves strong convergence.
\end{proof}
\section{Four scalar examples}
The examples display four contrasting cases for the compensating measure $\Lambda$: an absolutely continuous measure with random density and nonzero Brownian integrand, a singular continuous measure, an interior atom, and a terminal atom arising as the weak limit of regularized Riccati densities. The first has no minimizer for nonzero initial data before the terminal time, whereas the interior-atom example can admit a minimizer.

All four examples have $T=1$ and $n=m=1$. Coefficients not specified in an example are zero. \rev{We work directly at a stopping time in Section~6.1. In Sections~6.2--6.4 we first compute the value for deterministic $(t,x)$. The corresponding conditional cost identities give Assumption~2, so the identified \cad{} value matrices also represent the value at stopping times by aggregation.}

\begin{revision}
\subsection{Absolutely continuous compensation with random weights}
Let $dX_s=u_sds+X_s\,dW_s$, and put
\[
 P_s=e^{-(1-s)/2}\sin W_s,\qquad Z_s=e^{-(1-s)/2}\cos W_s,\qquad q_s=2+\sin W_s .
\]
Choose the bounded predictable weights $S_s=-P_s$, $Q_s=q_s-P_s-2Z_s$, $R_s=0$, and terminal weight $G=P_1$. The process $P$ solves $dP_s=Z_s\,dW_s$. For any initial pair $(\tau,\xi)$ and any admissible $u$, the product formula gives
\begin{align*}
 d(P_s X_s^2)&=[2P_sX_su_s+(P_s+2Z_s)X_s^2]ds+(2P_s+Z_s)X_s^2dW_s.
\end{align*}
In particular, the covariation of $P$ with $X^2$ supplies the term $2Z_sX_s^2ds$. The conditional state estimate preceding \eqref{eq:bounds} and the Burkholder--Davis--Gundy inequality justify taking conditional expectations, since
\[
 \E\left(\int_\tau^1|(2P_s+Z_s)X_s^2|^2ds\right)^{1/2}
 \le3\,\E\sup_{\tau\le s\le1}|X_s|^2<\infty .
\]
Adding the running cost cancels the mixed terms and leaves
\begin{equation}\label{eq:randomcost}
 J(\tau,\xi;u)=P_\tau\xi^2+\E_\tau\int_\tau^1 q_sX_s^2ds .
\end{equation}
For $k>1/2$ choose $u^{(k)}=-kX^{(k)}$. The linear equation has a square-integrable state for each fixed $k$, so this is admissible. The drift of $(X^{(k)})^2$ is $-(2k-1)(X^{(k)})^2$. Taking conditional expectation in its stopped \Ito{} formula, dropping the nonnegative final square and passing to the limit gives $\E_\tau\int_\tau^1(X_s^{(k)})^2ds\le\xi^2/(2k-1)$. Since $1\le q_s\le3$,
\begin{equation}\label{eq:randomapprox}
 0\le J(\tau,\xi;u^{(k)})-P_\tau\xi^2\le\frac{3\xi^2}{2k-1}\longrightarrow0 .
\end{equation}
Consequently,
\begin{equation}\label{eq:randomtriple}
 V(\tau,\xi)=P_\tau\xi^2,\qquad K=P,\quad L=Z,\quad \Lambda(ds)=q_sds .
\end{equation}
Indeed $N=0$, $M=K+S=0$, $H=0$, and $\RR=K+2L+Q=q$, so \eqref{eq:bsre} reads $dP_s=-q_sds+d\Lambda_s+Z_s\,dW_s$. This example has $c_0=1$, a nonzero Brownian integrand, and a strictly positive random density of compensation. If $\Prob(\tau<1,\xi\ne0)>0$, continuity makes $\int_\tau^1q_sX_s^2ds$ strictly positive on that event for every admissible $u$. Thus the value in \eqref{eq:randomtriple} is unattained for such initial data.
\end{revision}

\subsection{Singular continuous compensation}
Let $\kappa:[0,1]\to[0,1]$ be the standard Cantor function, used only in this example. It is continuous and nondecreasing, with $\kappa(0)=0$, $\kappa(1)=1$; its Stieltjes measure $d\kappa$ is atomless and supported on the middle-thirds Cantor set, which has Lebesgue measure zero. Take
\[
 dX_s=u_sds,\qquad Q=R=0,\qquad S_s=-\kappa(s),\qquad G=1 .
\]
Stieltjes integration by parts yields $d(\kappa(s)X_s^2)=X_s^2d\kappa(s)+2\kappa(s)X_su_sds$, and hence
\begin{equation}\label{eq:cantorcost}
 J(t,x;u)=\E_t\left[X_1^2-2\int_t^1\kappa(s)X_su_sds\right]
 =\kappa(t)x^2+\E_t\int_{(t,1]}X_s^2d\kappa(s) .
\end{equation}
For a local parameter $k>0$, take $u_s^{(k)}=-kxe^{-k(s-t)}$, so $X_s^{(k)}=xe^{-k(s-t)}$ and
\[
 \int_t^1|u_s^{(k)}|^2ds\le\frac{kx^2}{2},\qquad
 J(t,x;u^{(k)})-\kappa(t)x^2=x^2\int_{(t,1]}e^{-2k(s-t)}d\kappa(s)\longrightarrow0 .
\]
The last limit follows by dominated convergence against the finite measure $d\kappa$. Thus
\begin{equation}\label{eq:cantor}
 V(t,x)=\kappa(t)x^2,\qquad K_t=\kappa(t),\qquad L=0,\qquad \Lambda(ds)=d\kappa(s) .
\end{equation}
Here $N=0$, $M=K+S=0$, and $\RR=H=0$, so $dK_t=d\Lambda_t$. The Riccati matrix is continuous and nonconstant, and the compensation is purely singular continuous. All running coefficients are bounded; the singular measure enters through the value equation, while the original running cost is integrated against $ds$.

\subsection{A single interior jump}
Fix a local constant $a\in(0,1)$ and take
\[
 dX_s=u_sds,\qquad Q=R=0,\qquad S_s=-\ind_{(a,1]}(s),\qquad G=1 .
\]
The candidate value matrix is $K_t=\ind_{[a,1]}(t)$. Integration by parts, including its jump at $a$, gives
\begin{equation}\label{eq:atomcost}
 J(t,x;u)=K_t x^2+\ind_{\{t<a\}}\E_t X_a^2 .
\end{equation}
If $t<a$, the admissible control $u_s=-\frac{x}{a-t}\ind_{(t,a]}(s)$ gives $X_a=0$ and attains value zero. If $t\ge a$, the second term in \eqref{eq:atomcost} is absent and every admissible control has cost $x^2$. Therefore
\begin{equation}\label{eq:atom}
 V(t,x)=\ind_{[a,1]}(t)x^2,\qquad K_t=\ind_{[a,1]}(t),\qquad L=0,\qquad \Lambda(ds)=\delta_a(ds),
\end{equation}
where $\delta_a$ is the unit point mass at $a$. Since $S_s=-K_s$ for $ds$-almost every $s$, we have $N=M=H=\RR=0$ almost everywhere and $dK_t=d\Lambda_t=\delta_a(dt)$. The state remains continuous, while the value matrix has a jump. This example also shows that nonzero compensation can coexist with attainment.

\begin{revision}
At a random initial time, an admissible minimizer at $(\tau,\xi)$ exists if and only if
\[
 \E\left[\ind_{\{\tau<a\}}\frac{|\xi|^2}{a-\tau}\right]<\infty,
\]
with the integrand defined as zero on $\{\tau\ge a\}$. The residual in \eqref{eq:atomcost} is $\E_\tau[\ind_{\{\tau<a\}}X_a^2]$, interpreted as zero on $\{\tau\ge a\}$. A minimizer must have $X_a=0$ on $\{\tau<a\}$, where Cauchy--Schwarz gives
\[
 |\xi|^2=\left|\int_\tau^a u_sds\right|^2\le(a-\tau)\int_\tau^a|u_s|^2ds .
\]
Conversely, on $\{\tau<a\}$ the constant control $-\xi/(a-\tau)$ on $(\tau,a]$, extended by zero elsewhere, has finite expected energy under this condition and attains the value. Without the energy condition, implement this control only on $\{a-\tau\ge1/j\}$. It is admissible for every $j$, and the residual equals $\ind_{\{0<a-\tau<1/j\}}|\xi|^2\to0$ almost surely and in $L^1$. This also verifies the value formula directly for every random initial pair.
\end{revision}

\subsection{Explicit regularization converging to a terminal atom}
Take $dX_s=u_sds$, $Q=R=S=0$, and $G=1$. For $t<1$, the control $u_s=-x/(1-t)$ drives $X_1$ to zero. Thus
\[
 V(t,x)=0\quad(t<1),\qquad V(1,x)=x^2,
\]
and the value triple is $K_t=0$ for $t<1$, $K_1=1$, $L=0$, and $\Lambda(ds)=\delta_1(ds)$. For $\eps>0$, add the regularization term and write
\[
 J^\eps(t,x;u)=\E_t\left[X_1^2+\eps\int_t^1u_s^2ds\right].
\]
Completing the square, or solving $(K^\eps)'=(K^\eps)^2/\eps$ with $K_1^\eps=1$, gives
\begin{equation}\label{eq:atomreg}
 K_t^\eps=\frac{\eps}{\eps+1-t},\qquad L^\eps=0,\qquad H_t^\eps=\frac{\eps}{(\eps+1-t)^2}.
\end{equation}
The feedback $u_s^\eps=-K_s^\eps X_s^\eps/\eps$ has the explicit form
\[
 X_s^\eps=x\frac{\eps+1-s}{\eps+1-t},\qquad u_s^\eps=-\frac{x}{\eps+1-t},\qquad t\le s\le1 .
\]
Substitution gives $J^\eps(t,x;u^\eps)=K_t^\eps x^2$, and for $t<1$ its original-cost gap is
\begin{equation}\label{eq:atomgap}
 J(t,x;u^\eps)-V(t,x)=\frac{x^2\eps^2}{(\eps+1-t)^2}\longrightarrow0 .
\end{equation}
For each $t<1$, $K_t^\eps\downarrow0$, whereas $K_1^\eps=1$. Moreover, for a local test function $\varphi\in C^1([0,1])$,
\[
 \int_0^1\varphi(s)H_s^\eps ds=\varphi(1)-\varphi(0)\frac{\eps}{\eps+1}-\int_0^1\varphi'(s)K_s^\eps ds\longrightarrow\varphi(1).
\]
Since $\int_0^1H_s^\eps ds=1-\eps/(\eps+1)\le1$, uniform approximation extends this limit to every continuous test function. Hence
\begin{equation}\label{eq:atomweak}
 H_s^\eps ds\Longrightarrow\delta_1(ds)=\Lambda(ds) .
\end{equation}
The absolutely continuous Riccati terms concentrate at the terminal time and recover the atomic compensation. The convergence of $K^\eps$ is pointwise and is not uniform on $[0,1]$.

\begin{revision}
Pointwise positivity of $N$ does not exclude a terminal atom. Keep $dX_s=u_sds$, $G=1$, $Q=S=0$, and replace the control weight by $R_s=(1-s)^2$. For $t<1$ choose $0<h\le1-t$ and $u_s=-(x/h)\ind_{(1-h,1]}(s)$. Then $X_1=0$ and
\[
 J(t,x;u)=\frac{x^2}{h^2}\int_{1-h}^1(1-s)^2ds=\frac{x^2h}{3}.
\]
The nonnegative cost gives $K_t=0$ for $t<1$, $K_1=1$, and $\Lambda(ds)=\delta_1(ds)$, although $N_s=(1-s)^2>0$ for every $s<1$. This shows why \eqref{eq:localpos} requires a uniform lower bound at the right endpoint. For $x\ne0$ and $t<1$, zero cost would force $u=0$ almost everywhere and leave $X_1=x$, so the infimum is unattained.
\end{revision}

\section{Conclusion}
This paper establishes a Riccati representation of the value in degenerate stochastic LQ control, assuming that the conditional value satisfies a uniform quadratic lower bound at every stopping time. The resulting generalized Riccati equation contains a positive semidefinite compensating measure, which may have absolutely continuous, singular continuous, or atomic parts. A conditional residual identity uniquely characterizes the value solution among bounded generalized solutions.

Under positive quadratic control penalization, the nonlinear Riccati terms recover the Schur-complement drift together with the compensating measure. The costs of the penalized controls converge to the original value. If an optimal control exists, these controls converge strongly to the minimum-norm optimizer; otherwise, their $L^2$ norms diverge. Scalar examples show that attainment and continuity of the value matrix are distinct properties.

\end{document}